\documentclass[11pt,a4paper]{article}
\usepackage[T1]{fontenc}
\usepackage{lmodern,amsmath,amssymb,amscd,amsthm,booktabs,microtype}
\usepackage[left=30mm,right=30mm,top=23mm,bottom=25mm]{geometry}
\usepackage{graphicx,needspace}
\usepackage{xcolor}

\usepackage[hidelinks]{hyperref}
\hypersetup{
  pdftitle={Two fake quadrics with finite fundamental group},
  pdfauthor={Lev Borisov, Carlos Rito and Zolt\'an Szab\'o}
}
\newcommand{\PP}{\mathbb P}
\newcommand{\CC}{\mathbb C}
\newcommand{\QQ}{\mathbb Q}
\newcommand{\ZZ}{\mathbb Z}
\newcommand{\reg}{\mathrm{reg}}
\newcommand{\disc}{\operatorname{disc}}
\newcommand{\file}[1]{\texttt{\detokenize{#1}}}
\newtheorem{theorem}{Theorem}
\newtheorem{proposition}[theorem]{Proposition}
\newtheorem{lemma}[theorem]{Lemma}
\title{Two fake quadrics with finite fundamental group}
\author{Lev Borisov, Carlos Rito and Zolt\'an Szab\'o}
\date{}
\makeatletter
\renewcommand{\@maketitle}{%
  \begin{center}
    \vspace*{3mm}
    {\LARGE\@title\par}
    \vspace{0.65em}
    {\large\@author\par}
  \end{center}}
\makeatother

\begin{document}
\maketitle

\begin{abstract}
  We construct two fake quadrics with finite fundamental groups, of orders $4000$ and $875$,
  which answers a question of Hirzebruch.
  Each fake quadric is a degree-$8$ cover of a numerical Godeaux surface with singularities $2A_1+2A_3$. The first is a
cyclic cover of degree~$4$ of a numerical Campedelli surface, itself
a double cover of a Godeaux surface with torsion of order~$2$.
The second is obtained by extending the maximal abelian cover of the smooth locus of a simply
connected Godeaux surface. In both
cases we determine the fundamental group of the fake quadric from
the monodromy of the genus-$4$ bicanonical pencil on the Godeaux surface.
\end{abstract}

\section{Introduction}
In 1987 Hirzebruch asked whether a fake quadric can have finite fundamental group~\cite[p.~780]{Hirzebruch}.
The question was recalled later by D\v{z}ambi\'c~\cite[\S1]{Dzambic} and by Stix and
Vdovina~\cite[\S7.1]{SV}. We answer it in the affirmative.

A \emph{fake quadric} is a smooth minimal complex surface $S$ of general type with
$p_g(S)=q(S)=0$ and $K_S^2=8$. Noether's formula gives $c_2(S)=4$ and, since
$b_1(S)=2q(S)=0$, we have $b_2(S)=2$. Thus $S$ has the same Betti numbers as the smooth quadric
$\PP^1\times\PP^1$. In particular, the vanishing of $b_1(S)$ implies that $H_1(S,\ZZ)$,
the abelianization of $\pi_1(S)$, is finite.

Yet, as Hirzebruch observed, all the fake quadrics then known had
infinite fundamental group (see also Kotschick~\cite[p.~58]{Kotschick}).
Their universal cover was the bidisk $\mathbb H\times\mathbb H$.
A finite fundamental group would force the universal cover to be compact. A fake quadric
whose universal cover is not the bidisk was recently constructed in~\cite{Szabo}.
Its fundamental group is infinite, since it has a fibration over the sphere with $4$ multiple fibres.

Our main result is the following.

\begin{theorem}\label{thm:main}
There are two fake quadrics $S$ and $S'$ with fundamental groups
\[
  \pi_1(S)\simeq\operatorname{Heis}(\mathbb F_5)\rtimes\ZZ/32,\qquad
  \pi_1(S')\simeq\operatorname{Heis}(\mathbb F_5)\times\ZZ/7,
\]
of orders $4000$ and $875$, respectively
(see Sections~\ref{sec:firstgroup} and~\ref{sec:secondgroup} for their structure).

The surface $S$ is a $\ZZ/4$-cover of a numerical Campedelli
surface $V$ with singularities $A_1+2A_3$, itself a
double cover of a $\ZZ/2$-Godeaux surface $X$. The surface $S'$
is a $\ZZ/2\times\ZZ/4$-cover of a simply connected Godeaux surface $X'$.
Both $X$ and $X'$ have singularities $2A_1+2A_3$, and both maps of
degree~$8$ are \'etale over the respective smooth loci.
\end{theorem}

Here $\operatorname{Heis}(\mathbb F_5)$ is the Heisenberg group of upper triangular
$3\times3$ matrices over $\mathbb F_5$ with ones on the diagonal.

The surfaces $S$ and $S'$ first appeared in separate preprints;
this paper combines the two constructions.

Both examples attain the largest possible value of $K^2$ for a
smooth minimal surface of general type with $p_g=q=0$ and finite
fundamental group. Indeed, the Bogomolov--Miyaoka--Yau inequality
gives $K^2\leq 9$. At equality the universal cover is the complex
$2$-ball~\cite{Yau}, so the fundamental group is infinite.

The constructions originated in a search for singular Godeaux
surfaces. D\v{z}ambi\'c and Roulleau observed that if a quaternionic
fake quadric admits $\ZZ/2\times\ZZ/4$ as a group of automorphisms,
then the quotient is a numerical Godeaux surface with singularities
$2A_1+2A_3$~\cite[p.~114]{DR}. They left the existence of
such an action open.

The construction in~\cite{Rito} gives a Godeaux
surface with these singularities in the family $\mathcal M^1_2$ of
Dias--Rito~\cite{DiasRito}, together with a $\ZZ/2\times\ZZ/4$-cover
which is a fake quadric. Explicit bicanonical equations for the
$8$~fake quadrics arising as covers of two such Godeaux surfaces
are given in~\cite{BR}. For the
first example of the present paper, we mapped Barlow's $4$-dimensional
family of $\ZZ/2$-Godeaux surfaces~\cite{Barlow} into the family
$\mathcal M^0_1$ of Dias--Rito, where the equations made the
computations faster. In what follows we will denote this new
$\ZZ/2$-Godeaux surface with $2A_1+2A_3$ singularities by $X$.

In Section~\ref{sec:construction} we start with $4$~quadrics of Barlow
that define a surface $P\subset\PP^6$. The cyclic group of order~$8$ acts freely on $P$ with quotient the Campedelli surface $V$,
a double cover of $X$. To construct $S$ we show that the
local fundamental groups of $V$ inject into
\[
  H_1(V^{\reg},\ZZ)\simeq\ZZ/4\times\ZZ/8.
\]
Since $P\to V$ is \'etale, all three local groups lie in the
kernel of the surjection onto $\ZZ/8$ defined by this cover.
This kernel is a cyclic direct summand of order~$4$. Projection onto
it gives a cyclic cover of $V^{\reg}$ that extends to a smooth
surface $S$ over $V$.

The second construction grew out of our study of genus-$4$
fibrations on the blowup of the simply connected Barlow surface
at four points. By analogy with extremal rational elliptic
surfaces, we asked which configurations of eight
$(-2)$-curves could occur in the fibres of the bicanonical pencil
on a simply connected Godeaux surface. Eight is the maximum, since
the intersection matrix of these curves is negative definite and their
classes lie in the orthogonal complement of the canonical class,
a lattice of rank~$8$.

In the $8$-dimensional family of Schreyer and Stenger~\cite{SS,SS2},
each $(-2)$-curve is expected to impose one condition. Starting with
a surface with eight such curves, we kept seven of them and followed
the resulting one-parameter family numerically until an eighth curve
appeared. Repeating this procedure, we obtained the successive
configurations
\[
 A_5+A_2+A_1\longrightarrow E_7+A_1\longrightarrow E_8
 \longrightarrow A_7+A_1\longrightarrow E_7+A_1
 \longrightarrow 2A_3+2A_1.
\]
The two occurrences of $E_7+A_1$ correspond to different pencils.
In the last step we kept $A_3+A_2+2A_1$, and the new curve
extended the $A_2$ chain to an $A_3$ chain.

Contracting the eight curves on the resulting simply connected
Godeaux surface gives a surface $X'$. We refined the numerical solution to high
precision and, after a change of coordinates, recovered exact equations for the
pencil over $\QQ(\sqrt{-19})$. In Section~\ref{sec:g8} we use these
equations to verify the singularities of $X'$. We show that each
local fundamental group injects into
$H_1((X')^{\reg},\ZZ)\simeq\ZZ/2\times\ZZ/4$. Thus the maximal
abelian cover of $(X')^{\reg}$ extends to a smooth surface $S'$ over $X'$.

To compute the fundamental group, we use the bicanonical
pencil on $Z=X$ or $X'$. The singular members of the pencil with $t\ne\infty$ are irreducible.
Blowing up its base points on the smooth
locus $Z^{\reg}$ gives a fibration $Y\to\PP^1$ with a section.
The general fibre is a smooth curve of genus~$4$.  A theorem of
Shimada~\cite{Shimada} then provides a
way to compute  $\pi_1(Z^{\reg})$.
Given a fixed smooth fibre, one needs to quotient its $\pi_1$
by the relations obtained by going around each of the nodal singular fibres.
Alternatively one could compute the
isotopy class of the vanishing cycles. In this paper we use the monodromy approach; the computation is given in
Section~\ref{sec:graph}.

In Sections~\ref{sec:graph} and~\ref{sec:order} we find that
$Q=\pi_1(X^{\reg})$ and $Q'=\pi_1((X')^{\reg})$ have orders
$32000$ and $7000$, respectively.
Restricting each cover to the smooth locus of its base removes
only finitely many points from the corresponding fake quadric,
leaving its fundamental group unchanged. The resulting \'etale
covers of degree~$8$ thus identify $\pi_1(S)$ and $\pi_1(S')$ with
subgroups of index~$8$ in $Q$ and $Q'$, respectively. This gives
the orders $4000$ and $875$ in Theorem~\ref{thm:main}.

In Section~\ref{sec:firstgroup} we identify $\pi_1(V^{\reg})$ among
the subgroups of index~$2$ in $Q$ and compute its abelianization.
The four projections onto the kernel of $H_1(V^{\reg},\ZZ)\to\ZZ/8$
give four covers of $V$. Their composites with $V\to X$ are
non-Galois, and the four resulting surfaces have isomorphic
fundamental groups.
Since $S'\to X'$ restricts to the maximal abelian cover of
$(X')^{\reg}$, we can identify $\pi_1(S')$ with the commutator
subgroup $[Q',Q']$.

\subsection*{AI statement}
We used ChatGPT to help with some of the technical arguments in the
monodromy computations and to help write the Magma code in the
ancillary files. We also used Claude, in particular for the arithmetic
reconstruction of the second example. These AI tools were also used in revising the manuscript.
We take full responsibility for the correctness of the results in this paper.

\subsection*{Acknowledgements}
The authors thank Amir D\v{z}ambi\'c, Christian Glei\ss{}ner,
Roberto Pignatelli, Matthew Stover, John Voight, \.Inan\c{c} Baykur, J\'anos Koll\'ar,
Peter Kronheimer, Ciprian Manolescu, Tomasz Mrowka, Assaf Naor,
Peter Ozsv\'ath, Xavier Roulleau, Andr\'as Stipsicz and Giancarlo Urz\'ua
for helpful discussions.

The second author was financed by Portuguese funds through FCT
(Funda\c{c}\~ao para a Ci\^encia e a Tecnologia). This work was carried
out within project UID/00013/2025 of the Centro de Matem\'atica da
Universidade do Minho (CMAT/UM).
The third author was partially supported by the Simons Collaboration
Grant on New Structures in Low-Dimensional Topology
[SFI-MPS-LDT-00014760-14, Z.S.].

\subsection*{Notation and conventions}
The symbol $\equiv$ denotes
linear equivalence of divisors. For an integral surface $Y$, the
symbols $p_g(Y)$ and $q(Y)$ denote the geometric genus and irregularity
of a desingularization of $Y$.
The calculations for each section and appendix are in the ancillary file with the same
name, for example \file{Section_2_1.txt} for Section~\ref{sec:findX}.

\section{The first Godeaux surface}\label{sec:search}

\subsection{Finding \texorpdfstring{$X$}{X} in Barlow's family}\label{sec:findX}
For the $\ZZ/2$-Godeaux surfaces $X$ considered here, we work with
the canonical model $\widehat X$ of the \'etale double cover in its
tricanonical embedding $\widehat X\subset\PP^7$, using the equations
of Dias--Rito~\cite{DiasRito}. The bicanonical morphism
$f:\widehat X\to\PP^3$ is birational onto its image.
Since $K_{\widehat X}$ is ample, we have $2K_{\widehat X}\cdot D>0$
for every curve $D\subset\widehat X$. Thus $f$ contracts no curve
and is therefore finite. Its image is an octic since
$(2K_{\widehat X})^2=4\cdot 2=8$.

We first computed these octics directly from Barlow's
equations~\eqref{eq:barlow}. For the search we mapped Barlow's family
into the family $\mathcal M^0_1$ of Dias--Rito~\cite{DiasRito},
whose equations made it much faster to test the same octics for
singularities.

We searched for special members by examining the isolated singularities
of the octics away from their double curves. As in~\cite[\S\S3--4]{Rito},
we used interpolation over finite fields. Starting with Barlow's
$4$-dimensional family of Godeaux surfaces with $4$~nodes, we sampled
members with $6$~nodes and interpolated equations for a $2$-dimensional
locus. Within this locus we searched for members with singularities
$4A_1+A_3$. A second interpolation gave equations for a curve
$\Lambda\subset\mathbb A^9$ in the coordinates of Dias--Rito~\cite{DiasRito}.
We used these equations to guide the search and verified the singularities
of the resulting surface separately in characteristic~$0$.

We repeated the search on $\Lambda$ for $8$~distinct primes in order to
lift the solutions to characteristic~$0$. For each of these primes $p$,
we tested every $\mathbb F_p$-rational point of $\Lambda$ in the chosen
affine chart and found $4$~points giving singularities $2A_1+2A_3$.

We used the
fact that the affine span of a full set of conjugate points is defined
over $\QQ$. For each prime we computed the $6$~linear
equations of the affine $3$-plane spanned by the $4$~points.
We lifted these equations to $\QQ$ by the Chinese remainder theorem
and rational reconstruction, without matching points across primes.
Intersecting the resulting $3$-plane with $\Lambda$ over $\QQ$ gave
a single closed point of degree~$4$, with residue field
\[
                k=\QQ(r),\qquad r^4+r^3+3r^2+2r+4=0.
\]
We take $X$ to be the surface corresponding to the
embedding specified in Appendix~\ref{app:model}. In Section~\ref{sec:construction}
we verify that its only singularities are two nodes and two $A_3$ points.

The bicanonical pencil gives a rational map $X\dashrightarrow\PP^1$ and
distinguishes the $4$~Galois conjugate surfaces.
Let $a,b$ be the parameters of the members through the two $A_3$ points
and $c,d$ those of the members through the two nodes
(Appendix~\ref{app:model}). These parameters are distinct. The quantity
\[
          \eta=\frac{(a-b)^2(c-d)^2}{(a-c)(a-d)(b-c)(b-d)}
\]
is unchanged by a projective change of parameter or by interchanging
the members of either pair. It is therefore an invariant of $X$.
Magma verifies that $\eta$ generates $k$, so its values under the
$4$~embeddings of $k$ are distinct. In particular, $X$ is not
isomorphic to its complex conjugate.

\subsection{The Campedelli double cover}\label{sec:construction}
Barlow's complete intersection $P$ and the fake quadric $S$ are cyclic
covers of the Campedelli surface $V$.
In the diagram below, subscripts indicate the singularities.
\[
\begin{CD}
 @. P_{8A_1+16A_3}\\
 @. @V{\rho}V{8{:}1}V\\
 S_{\varnothing} @>{4{:}1}>> V_{A_1+2A_3} @>{2{:}1}>{\varphi}> X_{2A_1+2A_3}
\end{CD}
\]

In Barlow's construction~\cite{Barlow}, let $P\subset\PP^6$ be the
complete intersection
\begin{equation}\label{eq:barlow}
\begin{aligned}
       x_1x_7+x_2x_6+x_3x_5+x_4^2&=0,\\
       x_1^2+a_1x_3x_7+a_2x_4x_6+a_3x_5^2&=0,\\
       a_4x_1x_3+x_2^2+x_5x_7+x_6^2&=0,\\
       a_1x_1x_5+a_2x_2x_4+x_3^2+a_3x_7^2&=0.
\end{aligned}
\end{equation}
For the member $X$ chosen in Section~\ref{sec:findX}, the coefficients
$a_1,\ldots,a_4$ lie in a number field of degree~$16$.
More precisely, we obtain this field from $k=\QQ(r)$ by adjoining
first $a_3$ and then $a_2$. We may take
\[
\begin{aligned}
 250000a_3^2&=-1000(67r^3+252r^2-52r+643)a_3
                +16027r^3-2876r^2+27632r+14575,\\[3pt]
 5a_2^2&=(4r^3-16r^2+16r-24)a_3,\\[3pt]
 950a_1&=10(112r^3+180r^2+296r+78)a_3
                +83r^3+92r^2+180r+411,\\[3pt]
 25a_4&=53r^3+215r^2+354r+312.
\end{aligned}
\]
Fix a primitive eighth root of unity $\zeta_8$ and define $\sigma$
by $\sigma^*x_i=\zeta_8^i x_i$. The quadrics have weights $0,2,4,6$ modulo~$8$.
The two projective eigenspaces of $\sigma^4$, defined by
$x_1=x_3=x_5=x_7=0$ and $x_2=x_4=x_6=0$, both miss $P$. Since every nontrivial subgroup of
$\langle\sigma\rangle$ contains $\sigma^4$, the quotient
\[
                    \rho:P\longrightarrow V=P/\langle\sigma\rangle
\]
is \'etale of degree~$8$.

The involution $a$ of $P$ given by
\[
  a(x_1:\cdots:x_7)=(x_3:x_6:x_1:x_4:x_7:x_2:x_5)
\]
satisfies $a\sigma a^{-1}=\sigma^3$, so it induces an involution $\bar a$ on $V$.
The quotient map $\varphi:V\to X=V/\langle\bar a\rangle$ is a double
cover.

The surfaces $V$ and $P$ have only rational double points
(as we verify below), so we may compute $K^2$, $p_g$ and $q$ on
these models. As in Barlow's construction, the complete intersection~\eqref{eq:barlow}
has $K_P=\mathcal O_P(1)$ by adjunction, $K_P^2=16$, $p_g(P)=7$ and
$q(P)=0$. Thus $\chi(\mathcal O_P)=8$. The degree-$8$ \'etale cover
gives $K_V^2=2$ and $\chi(\mathcal O_V)=1$. Since $q(V)\le q(P)=0$,
we obtain $p_g(V)=0$. Moreover, $K_V$ is ample since
$\rho^*K_V\equiv K_P$. Thus $V$ is the canonical model of a numerical
Campedelli surface.

The bicanonical octic of Section~\ref{sec:findX} is defined over the
quartic field $k$. Away from its double curves, it has $8$~geometric
singular points. Exactly $4$~are $k$-rational, and Magma identifies
them as type $A_3$ using \texttt{IsSimpleSurfaceSingularity}.
The residual Jacobian scheme is reduced of degree~$4$, so the other
$4$~points have nonsingular Hessian and are nodes. The covering
involution pairs the points of each type, giving two nodes and two
$A_3$ points on $X$.

Magma verifies in characteristic zero that the singular scheme of $P$
has length~$56$. Since $P$ is a complete intersection with isolated
singularities, it is normal, as are its quotients $V$ and $X$.
The map $\rho$ is \'etale of degree~$8$, so the singular scheme
of $V$ has length~$7$.

A point $\rho(p)\in V$ is fixed by the involution $\bar a$ if and only if
$a(p)=\sigma^j(p)$ for some $j$. Since $(\sigma^{-j}a)^2=\sigma^{-4j}$ and
$\langle\sigma\rangle$ acts freely, $j$ is even. The four involutions
$\sigma^{2i}a$, $0\le i<4$, are conjugate and have disjoint fixed loci.
Magma finds that $a$ fixes six points on $P$, two of them singular.
Hence $\bar a$ fixes two smooth points and one singular point on $V$.

A punctured neighbourhood of an $A_3$ point has fundamental group
$\ZZ/4$, so its unique connected double cover is induced by
$\CC^2/\mu_2\to\CC^2/\mu_4$, where $\mu_m$ acts by
$(u,v)\mapsto(\zeta u,\zeta^{-1}v)$ for $\zeta\in\mu_m$.
Thus each $A_3$ point of $X$ lifts either to two $A_3$ points or to
one node fixed by $\bar a$. The latter can occur at most once.
An $A_n$ point contributes
$n$ to the length of the singular scheme, so these two fibres contribute
at least $2\cdot3+1=7$. Thus one $A_3$ point lifts to a node, the other
to two $A_3$ points, and $V$ is smooth elsewhere.
An unramified node would lift to two further nodes. Hence the two
nodes of $X$ lift to the two smooth fixed points of $\bar a$.
This accounts for all fixed points and singularities of $V$, so $X$ has
no other singularities and $\varphi$ is \'etale over $X^{\reg}$.

The elements of $G=\langle\sigma,a\rangle$ with fixed points on $P$ are the
involutions $\sigma^{2i}a$, and they generate the subgroup $\langle\sigma^2,a\rangle$
of index~$2$. As the complete intersection $P$ is simply connected, Armstrong's
theorem~\cite{Armstrong} gives $\pi_1(X)=\pi_1(P/G)\simeq\ZZ/2$, and the same holds
for the resolution of $X$, since its singularities are rational double points.
So $X$ is a $\ZZ/2$-Godeaux surface, with $K_X^2=K_V^2/2=1$ and $p_g(X)=q(X)=0$.

\section{The second Godeaux surface}\label{sec:g8}

\subsection{The equations of the pencil}\label{sec:g8model}
In the family of Schreyer and Stenger~\cite{SS,SS2} the bicanonical
pencil has four base points, and the tricanonical system embeds a
general member of the pencil as the complete intersection of a quadric and a cubic
in $\PP^3$. To search for a point of type $A_{m-1}$ we look for a
nodal member with local equation $xy=\varphi(z)$, where $\varphi$
has a zero of order~$m$. Since the position of the zero is free,
this gives $m-1$ expected conditions. The two $A_3$ points and the
two nodes thus account for all $8$ parameters.

We imposed seven of the eight conditions and followed the resulting
curves numerically. We then refined an approximate solution of the
eighth condition by iteration. For $X'$ this gave sufficient precision
to recover exact equations for the pencil. We give them here and
verify the properties we need directly.

Let $z$ be an affine coordinate on $\PP^1$ and $(a:b:c:d)$ coordinates
on $\PP^3$. Put $\omega=(1+\sqrt{-19})/2$, with $\operatorname{Im}\omega>0$.
The member of the pencil over $z$ lies on  the quadric
\begin{equation}\label{eq:qz}
  \mathcal Q(z)=f(z)P(z)+g(z)R(z)=0,
\end{equation}
where
\[
\begin{aligned}
 f&=4-(5-\omega)z+(6+3\omega)z^2-(4+3\omega)z^3
                   -(8-2\omega)z^4+(6-\omega)z^5,\\
 g&=\omega-1-(1+2\omega)z-(2-2\omega)z^2+(2-3\omega)z^3
                   +\omega z^4+\omega z^5.
\end{aligned}
\]
The following array specifies $P$ and $R$. Each pair $(i,j)$ stands
for $i+j\omega$.
\[
\renewcommand{\arraystretch}{1.04}
\begin{array}{c|rrr|rrr}
 &\multicolumn{3}{c|}{P}&\multicolumn{3}{c}{R}\\
 &1&z&z^2&1&z&z^2\\ \hline
 a^2&(0,0)&(3,-2)&(1,-2)&(-2,0)&(6,0)&(5,0)\\
 ab&(2,1)&(-7,1)&(-7,2)&(2,2)&(-6,-3)&(-5,-4)\\
 ac&(0,3)&(-1,0)&(-7,1)&(-8,4)&(2,1)&(1,-5)\\
 b^2&(-1,-1)&(3,1)&(0,0)&(0,-2)&(-5,3)&(0,2)\\
 bc&(-3,-1)&(2,0)&(1,-3)&(0,-6)&(-7,-1)&(1,3)\\
 c^2&(-6,-2)&(6,0)&(6,-4)&(8,-8)&(-2,0)&(4,2)\\
 ad&(-1,0)&(-2,0)&(5,-2)&(2,0)&(-1,-4)&(5,2)\\
 bd&(3,-2)&(-2,3)&(-1,-1)&(8,0)&(-7,0)&(-1,-1)\\
 cd&(5,-1)&(-6,2)&(3,1)&(4,2)&(-1,-1)&(-3,1)\\
 d^2&(2,0)&(-3,0)&(1,0)&(0,2)&(2,-2)&(-1,0)
\end{array}
\]

\smallskip
Write $A=\PP^1\times\PP^3$ and let $W\subset A$ be the hypersurface
of bidegree $(7,2)$ defined by~\eqref{eq:qz}.
To cut out the members on their quadrics, we look for cubics $\mathcal C_+(z)$ for $z\ne\infty$ and
$\mathcal C_-(1/z)$ for $z\ne0$, whose coefficients are polynomials of
degree at most~$6$ in $z$ and in $1/z$, such that
\[
 \mathcal C_+(z)-z^{-6}\mathcal C_-(1/z)=\mathcal Q(z)L(z),
\]
where $L$ is linear in $a,b,c,d$ with Laurent polynomial coefficients in $z$.
Then for $z\ne0,\infty$ the two cubics cut the same curve on the
quadric, so they define a surface $T\subset W$.

Write $\mathcal Q=\sum_{i=0}^7 Q_i z^i$. The left side above has only
the powers $z^k$ with $0\le k\le6$ or $-12\le k\le-6$. Hence
$L=\sum_{j=1}^{12}z^{-j}\ell_j$ with $\ell_j$ linear, and the terms of
$\mathcal QL$ with $-5\le k\le-1$ vanish:
\begin{equation}\label{eq:glue}
  \sum_{i=0}^7 Q_i\ell_{i+j}=0,\qquad 1\le j\le5 .
\end{equation}
Conversely, splitting $\mathcal QL$ into the terms with $k\ge0$ and
$k\le-6$ turns each solution into a pair $\mathcal C_\pm$, with
\[
 \mathcal C_+(z)=\sum_{k=0}^6 z^k\sum_{j=1}^{7-k}Q_{k+j}\ell_j .
\]
This system of $100$ scalar equations in $48$ unknowns has rank~$47$,
so the pair is unique up to scale. By the restriction sequence
$0\to\mathcal O_A(-13,1)\xrightarrow{\mathcal Q}\mathcal O_A(-6,3)\to\mathcal O_W(-6,3)\to0$,
the pairs $\mathcal C_\pm$ are exactly the sections of $\mathcal O_W(-6,3)$.
We use the following solution,
where $(i,j)$ again stands for $i+j\omega$.
\[
\renewcommand{\arraystretch}{1.04}
\begin{array}{c|rrrr}
 &a&b&c&d\\ \hline
 \ell_{1}&(-5713,-4776)&(-5632,-985)&(17287,-10468)&(-588,3027)\\
 \ell_{2}&(6905,2677)&(-1761,-3114)&(4933,-4507)&(-3145,1866)\\
 \ell_{3}&(6612,309)&(439,-1007)&(-776,921)&(307,289)\\
 \ell_{4}&(-3127,-546)&(1330,567)&(1769,786)&(-122,-597)\\
 \ell_{5}&(-3211,1071)&(349,604)&(-215,-681)&(-1251,128)\\
 \ell_{6}&(1954,45)&(-689,471)&(-2666,313)&(19,383)\\
 \ell_{7}&(275,-1112)&(-432,539)&(-309,732)&(180,-105)\\
 \ell_{8}&(-2331,225)&(163,270)&(833,-495)&(-741,50)\\
 \ell_{9}&(116,785)&(-725,45)&(-1592,-731)&(-329,189)\\
 \ell_{10}&(1253,-298)&(-1862,587)&(-2555,122)&(-322,-145)\\
 \ell_{11}&(-1327,83)&(-1143,1212)&(-2187,-101)&(-1527,80)\\
 \ell_{12}&(-2230,2121)&(451,1275)&(-5778,-347)&(-1865,579)
\end{array}
\]
The calculation of the $\ell_j$ is in the ancillary file
\file{Section_3_1.txt}. The coefficients of $\mathcal C_+$ are listed in
Appendix~\ref{app:g8}.

\subsection{The singular members}\label{sec:g8fibres}

The search in Section~\ref{sec:g8model} looked numerically for two
$A_3$ points and two $A_1$ points. With the exact equations we can
check them directly. The two $A_3$ points lie over the first two values
below, and the two $A_1$ points over the roots of the quadratic
equation:
\begin{equation}\label{eq:g8values}
 -\frac{17+5\omega}{9-4\omega},\qquad \frac{1+\omega}{3},
 \qquad (1+81\omega)z^2-(104+42\omega)z+29+50\omega=0 .
\end{equation}

\begin{proposition}\label{prop:members}
The projection $T\to\PP^1$ has $19$ singular fibres. Each is
irreducible with a single ordinary node. In local analytic coordinates
the projection at the node is given by
\[
                \{xy=s^m\}\longrightarrow\CC,\qquad(x,y,s)\longmapsto s
\]
with $m=1$ for $15$ members, $m=2$ for two and $m=4$ for two.
\end{proposition}

\begin{proof}
A Godeaux surface blown up at four points has Euler number $15$. So
for the surfaces of~\cite{SS} the singular fibres contribute
$15-2(2-2\cdot4)=27$. For $T$ we get this count directly. Let
$\Delta(z)$ be the discriminant of $\mathcal Q(z)$ and
$\mathcal C_+(z)$. The discriminant has degrees $33$ and $34$ in the
coefficients of the quadric and the cubic
\cite[Th\'eor\`eme~1.3]{Benoist}, and it does not change when a
multiple of the quadric is added to the cubic. By the relation
between $\mathcal C_+$ and $\mathcal C_-$ in Section~\ref{sec:g8model}, $z^{-27}\Delta(z)$ is a polynomial in $1/z$. As
$\Delta(1)\ne0$, the polynomial $\Delta$ has $7\cdot33-6\cdot34=27$
zeros on $\PP^1$, counted with multiplicity.

At each value $z_0$ in~\eqref{eq:g8values} the fibre has a node at a
smooth point of the quadric. Near the node, the critical value of
$\mathcal C_+$ on the quadric vanishes to order $m=4,4,2,2$ in $z-z_0$,
respectively, so $T$ is locally $xy=s^m$. These calculations are in
the ancillary file \file{Section_3_2.txt}.

Fifteen further fibres have a node with $m=1$, so $T$ is smooth there.
Three of them lie over $t=0,-1,\infty$ in the coordinate of
Appendix~\ref{app:g8} and are checked in the same way. The other twelve
are located numerically in Appendix~\ref{app:g8nodes}. Counted with
multiplicity, these nodes give $4+4+2+2+15=27$ zeros of $\Delta$, so
there are no other singular points.

Finally on the quadric, two components of a fibre would meet at least three
times, so a fibre with a single node is irreducible.

\end{proof}

\subsection{The Godeaux surface}\label{sec:g8surface}
The surface $T$ was found as a Godeaux surface in the family of Schreyer and Stenger~\cite{SS},
blown up at the four base points of its bicanonical pencil.
Since its exact equations were recovered from a numerical solution, and it is a special
member of the family, we check the main properties directly.

The fibration $T\to\PP^1$ has four disjoint sections $E_i$. Indeed, in
the coordinates of Appendix~\ref{app:g8}, every quadric and the cubic
vanish at the four coordinate vertices. Every fibre is smooth at these
points (Appendix~\ref{app:g8}).

Let $L$ and $H$ be the classes on $T$ of a fibre and of a hyperplane
section. By adjunction, $K_T\equiv H-L$. So $K_TE_i=-1$, and
the $E_i$ have square $-1$. Contracting them gives $\rho\colon T\to X'$. The class
of $T$ in $\PP^1\times\PP^3$ is $(7L+2H)(-6L+3H)$, so $L^2=0$, $LH=6$
and $H^2=9$. Hence $K_T^2=-3$ and $K_{X'}^2=1$. By
Proposition~\ref{prop:members}, the resolution of $T$ has Euler number
$2(2-2\cdot4)+27=15$. So the resolution of $X'$ has Euler number $11$,
and Noether's formula gives $\chi=(1+11)/12=1$. 

The fundamental group of the smooth locus of $X'$ is finite
(Section~\ref{sec:secondgroup}), and $\pi_1$ of the resolution is a
quotient of it. So $b_1=0$, hence $q=0$ and $p_g=\chi-1=0$.

A member $D$ of the pencil on $\widetilde{X'}$ has $D^2=4$ and $K\cdot D=2$,
so $D-2K$ is orthogonal to $K$ and has square~$0$. As $b^+=2p_g+1=1$, it is
numerically trivial. A $(-1)$-curve would then meet $D$ negatively and lie in
every member of the pencil. Thus $\widetilde{X'}$ is minimal, and $X'$ is a
numerical Godeaux surface with singularities $2A_1+2A_3$.
It is simply connected, and the pencil is its bicanonical pencil
(Section~\ref{sec:secondgroup}).

\section{The bicanonical pencils and \texorpdfstring{$\pi_1(Z^{\reg})$}{the fundamental group of the smooth locus}}\label{sec:pencil}
In this section and the next, $Z$ denotes either $X$ or $X'$.
Write $D_t$ for the member of the bicanonical pencil with parameter $t$.
Our goal is to give a presentation of $\pi_1(Z^{\reg})$ in terms of its monodromy.
We first blow up the base points and remove the fibre at infinity. Then we go around the
remaining singular fibres.

\subsection{The fibrations and the fibre at infinity}\label{sec:infinity}
\begingroup
\setlength{\baselineskip}{12.7pt}
\setlength{\abovedisplayskip}{5pt plus 2pt minus 3pt}
\setlength{\belowdisplayskip}{5pt plus 2pt minus 3pt}
\setlength{\belowdisplayshortskip}{4pt plus 2pt minus 2pt}
\noindent\emph{The first pencil.} A general member of $|2K_X|$ on the Godeaux surface of
Section~\ref{sec:construction} is a smooth curve of genus~$4$.
Let $\tau$ be the class of order~$2$ defining the \'etale double
cover $\widehat X\to X$.
The pencil is generated by $2C_\tau$ and $D_0$, where $C_\tau\in|K_X+\tau|$
and $D_0$ is the member at $t=0$ (Appendix~\ref{app:model}).
The two points of $C_\tau\cap D_0$ lie in $X^{\reg}$ and the intersections
are transverse since $C_\tau\cdot D_0=(K_X+\tau)\cdot 2K_X=2$.
Locally the pencil is $y=tx^2$, with $C_\tau=\{x=0\}$, so two general
members meet with multiplicity~$2$ at each base point. Blowing up
$X^{\reg}$ twice over each base point resolves the pencil, giving
a surface $Y$ and a morphism
\[
  f\colon Y\to\PP^1_t.
\]
Each second exceptional curve maps isomorphically to $\PP^1_t$.
Choose one as a section $s$ and denote the corresponding base point
of the pencil by $q_*$. The fibre at $\infty$ is thus
\[
  f^{-1}(\infty)=2\widetilde C_\tau+R_1+R_2,
\]
where $R_1,R_2$ are the strict transforms of the first exceptional curves,
with $R_1$ lying over $q_*$. The section intersects $R_1$ transversely.

As shown in Appendix~\ref{app:model}, there are precisely $13$ singular
members $D_a$ with $a\ne\infty$. All are irreducible, including the four
through the singular points of $X$.
Each fibre $f^{-1}(a)\simeq D_a\cap X^{\reg}$ is therefore irreducible,
being a nonempty Zariski open subset of $D_a$.
Putting an irreducible curve $D$ back into a smooth surface amounts to
killing one meridian, a small circle in a transverse disk at a smooth
point of $D$~\cite{Shimada}.
If a smooth rational curve meets $D$ transversely at just one point,
putting back $D$ leaves $\pi_1$ unchanged.

We keep all $13$ of these fibres and omit only the fibre at infinity.
Since the fibre is reducible, we must check a meridian of each
of its components.
To see that this leaves $\pi_1(Y)$ unchanged, we put its components back
in two stages. The strict transform $\widetilde C_\tau$ is irreducible since $K_X$ is
ample Cartier and $K_X\cdot C_\tau=1$.

Starting with $Y^\circ=f^{-1}(\CC)$, we first put back
$R_1\setminus\widetilde C_\tau$ and $R_2\setminus\widetilde C_\tau$.
Their meridians contract on the respective sections, which meet them
transversely at one point each. We can now put back $\widetilde C_\tau$,
since its meridian contracts in $R_1\setminus\widetilde C_\tau\simeq\CC$
by transversality at the unique intersection point.
As blowups also preserve the fundamental group, we obtain
\[
  \pi_1(Y^\circ)\simeq\pi_1(Y)\simeq\pi_1(X^{\reg}).
\]

\noindent\emph{The second pencil.}
This case is simpler. The pencil on $X'$ has four distinct base points, so we
blow up each of them once, and $Y$ is the smooth locus of the surface
$T$ of Section~\ref{sec:g8}. Take the section $s$ corresponding to the vertex $(0:0:1:0)$
in the coordinates $(x:y:v:l)$ of Appendix~\ref{app:g8proj}, and write $q_*$ for its
image on $X'$. By Proposition~\ref{prop:members}, the pencil has $19$ singular
members, all irreducible, and they stay irreducible when we remove the
singular points of $X'$. In the coordinate $t$ of Appendix~\ref{app:g8proj}, one of
them lies over $t=\infty$. Notice that this time the fibre at infinity is
irreducible, and its meridian bounds a disk in the section. This gives
$\pi_1(Y^\circ)\simeq\pi_1((X')^{\reg})$ for $Y^\circ=f^{-1}(\CC)$.

\subsection{The monodromy relations}\label{sec:monodromy-relations}
Let $U\subset\CC$ be the complement of the $n$ finite parameters $a$
corresponding to singular members $D_a$ of the pencil
considered in Section~\ref{sec:infinity}. Here $n=13$ for $X$ and $n=18$ for $X'$.
Over $U$ the map $f$ is smooth and proper, hence a locally trivial
differentiable fibre bundle. Write $C_t=f^{-1}(t)$ for $t\in U$.
From now on $C$ denotes the reference fibre $C_{t_0}$, with base point
$p_1=s(t_0)$. We choose $t_0$ as in Appendix~\ref{app:loops} for $X$
and Appendix~\ref{app:g8loops} for $X'$.

Let $t$ traverse a loop in $U$ based at $t_0$ around one of the
$n$~parameters $a$. As $s(t)$ travels along the section, the fibre $C_t$
goes around $f^{-1}(a)$ and returns to $C$. The return map $M\colon C\to C$
fixes $p_1$. The induced automorphism $M_*$ of $\pi_1(C,p_1)$ depends
only on the class of the loop in $\pi_1(U,t_0)$.

Carry a loop $\gamma$ in $C$ based at $p_1$ along with the fibre.
Its successive positions give a homotopy from $\gamma$ to $M\circ\gamma$.
The loop traced by $p_1$ contracts in $s(\CC)$. Thus the map
\[
  j_1\colon\pi_1(C,p_1)\to\pi_1(Y^\circ,p_1)
\]
induced by inclusion satisfies, for $x=[\gamma]$,
\begin{equation}\label{eq:variation}
             j_1(M_*(x))=j_1(x).
\end{equation}

We use~\eqref{eq:variation} for the monodromy around all $n$~parameters.
For $n-4$ of them the unique singular point of $D_a$ is a smooth
point of $Z$, and for the other $4$ it is a singular point of $Z$
(see Appendix~\ref{app:model} for $X$ and Proposition~\ref{prop:members} for $X'$).
In the latter case this point is missing from
$f^{-1}(a)\simeq D_a\cap Z^{\reg}$, so the fibre is smooth but
noncompact.

These relations suffice by Shimada's version of the
Zariski--van Kampen theorem~\cite[Theorem~5.7.1]{Shimada} that applies in
both cases. For $f\colon Y^\circ\to\CC$ the total space is smooth,
the base is simply connected, and $f$ has a section and is locally
trivial over $U$. The only condition on the fibres over
$\CC\setminus U$ is irreducibility, which holds by
Section~\ref{sec:infinity}. Thus $j_1$ is surjective, and $\pi_1(Z^{\reg})$
is the quotient of $\pi_1(C,p_1)$ by the relations $M_*(x)=x$. It suffices
to take generators $x$ of $\pi_1(C,p_1)$ and the $n$~loops generating
$\pi_1(U,t_0)$ in Appendix~\ref{app:loops} for $X$ and in
Appendix~\ref{app:g8loops} for $X'$.
\par\endgroup

\section{Monodromy on the reference fibre}\label{sec:graph}
\subsection{A graph with 14 edges}\label{sec:curve}

In this section we compute the monodromy actions on $\pi_1$ of the reference
fibre $C$, a curve of genus~$4$. 
We will use the fact that $C$ is given  as a simply branched
$4$-sheeted cover of $\PP^1$. A choice of arcs to the branch values  gives
a CW decomposition of $C$. A spanning tree then gives a presentation of $\pi_1(C,p_1)$ with one generator for each edge outside
a spanning tree and one relation for each face. The
computation is carried out by the Magma code in the ancillary file
\file{Section_5.txt}; here we describe its steps.

\bigskip
\noindent\emph{The projection for $X$.}
As shown in Appendix~\ref{app:model}, the invariant coordinate $u=y_1/y_3$
gives a degree-$4$ map $p_t:C_t\to\PP^1_u$ on a general member of the pencil.
The $u$-coordinates of the two base points of the pencil differ by a sign.
Let $q_*$ be the one for which $u$ has
positive real part, and set $u_*=u(q_*)$. Since the section $s$
lies over $q_*$, we have $p_t(s(t))=u_*$.

For $p=p_{t_0}$ use the coordinate
\[
       \bar u=\frac{\lambda}{u-u_*},\qquad \lambda=-2-\mathrm{i}.
\]
This puts $u_*$ at infinity and gives the $14$~simple branch
values distinct real parts (Appendix~\ref{app:roots}).

\noindent\emph{The projection for $X'$.}
The reference fibre $C\subset\PP^3$ is the complete intersection of
a quadric and a cubic. We project it from the line joining the
first two coordinate vertices, subtracting these two points. The resulting
map has degree~$4$. We take $\bar u=w$ in the coordinates $(x:y:v:l)$ of
Appendix~\ref{app:g8proj}, with the vertex $(0:0:1:0)$ over $u_*=\infty$.
Again the $14$ branch values have distinct real parts.

\noindent\emph{The graph.}
The following of course is standard, but it is helpful to spell out the conventions.

Label the branch
values $b_1,\ldots,b_{14}$ from left to right in the $\bar u$-plane.
The $j$-th arc is the vertical ray drawn upwards from $b_j$ to $u_*$.
The arcs meet only at $u_*$ and form a tree. They appear in
counterclockwise order $1,\ldots,14$ around $u_*$.

Of the $4$~points over $u_*$, one is $p_1=s(t_0)$. Label the other
$3$~points $p_2,p_3,p_4$ in order of increasing real part of $(y_0/y_3)^2$
in the first case (Appendix~\ref{app:roots}) and as in
Appendix~\ref{app:g8} in the second.
Near $u_*$ the cover
has four sheets, and sheet~$i$ is the one containing $p_i$.

Let $r_j$ be the ramification point above $b_j$. Two lifts of the $j$-th
arc meet at $r_j$ and form an edge $e_j$ from $p_{i_j}$ to $p_{k_j}$,
with $i_j<k_j$. The other two lifts end at unramified points, and we
discard them. The resulting graph $\Gamma$ has $4$~vertices, $14$~edges
and $4$~faces.

Cutting $\PP^1$ along the fourteen arcs gives a disk whose interior
lifts to four disjoint open disks. The four face words are obtained
by lifting the product $c_1\cdots c_{14}$ of the meridians of
Section~\ref{sec:hurwitz}, starting at each of the four points
above $u_*$.

The rule for writing a face word is as follows. Start at one of the
vertices $p_1,\ldots,p_4$ and consider the edges $e_1,\ldots,e_{14}$
in that order. Whenever $e_j$ meets the current vertex, traverse it
and record $e_j$ if the vertex index increases and $e_j^{-1}$ if it
decreases. Otherwise skip it. Starting at each vertex in turn
gives the $4$~face words.

\begin{table}[!ht]
\centering
\setlength{\abovecaptionskip}{0pt}
\setlength{\belowcaptionskip}{5pt}
\caption{Endpoint labels $(i_j,k_j)$ of the $14$ edges, computed in
Appendices~\ref{app:roots} and~\ref{app:g8loops}.}
\label{tab:endpoints}
\small\setlength{\arraycolsep}{3pt}
\(\begin{array}{@{}c|*{14}{c}@{}}
 j&1&2&3&4&5&6&7&8&9&10&11&12&13&14\\
 X&(1,4)&(1,3)&(2,3)&(1,3)&(3,4)&(1,3)&(1,3)&
           (2,3)&(2,3)&(1,4)&(2,4)&(3,4)&(3,4)&(1,3)\\
 X'&(1,3)&(1,2)&(2,4)&(3,4)&(1,3)&(1,3)&(3,4)&
           (2,4)&(3,4)&(1,3)&(1,3)&(1,4)&(2,3)&(2,4)
\end{array}\)
\end{table}

For example, in the first row start at $p_3$. The edge $e_1$ misses $p_3$, so we first
traverse $e_2$ backwards to $p_1$. We skip $e_3$ and take $e_4$ back
to $p_3$. Continuing in this way gives the boundary walk
\[
 p_3\xrightarrow{e_2^{-1}}p_1\xrightarrow{e_4}p_3\xrightarrow{e_5}p_4
    \xrightarrow{e_{10}^{-1}}p_1\xrightarrow{e_{14}}p_3.
\]
Notice that the boundary walk of a face may visit the same vertex more than once.

We choose the spanning tree $T=\{e_1,e_2,e_3\}$. To compute the
monodromy, we associate to each edge $e_j$ a loop based at $p_1$.
The unique paths $\alpha_i$ in $T$ from $p_1$ to $p_i$ are
\[
 \begin{array}{c|cccc}
       &\alpha_1&\alpha_2&\alpha_3&\alpha_4\\ \hline
   X   &1&e_2e_3^{-1}&e_2&e_1\\
   X'  &1&e_2&e_1&e_2e_3
 \end{array}
\]
For $j=1,\ldots,14$ we define
\begin{equation}\label{eq:gen}
        x_j=[\alpha_{i_j}\,e_j\,\alpha_{k_j}^{-1}]\in\pi_1(C,p_1).
\end{equation}
For instance, for $X$ we have $x_1=[e_1e_1^{-1}]=1$ and $x_4=[e_4e_2^{-1}]$.

By van Kampen, $\pi_1(C,p_1)$ has a presentation with generators
$x_1,\ldots,x_{14}$ and $7$~relations. The $3$~tree relations
are $x_1=x_2=x_3=1$. Replacing each $e_j^{\pm1}$ by $x_j^{\pm1}$
in the face words gives for $X$ the $4$~face relations
\begin{equation}\label{eq:faces}
\begin{array}{c|l}
\text{initial sheet}&\text{face relation}\\ \hline
1&x_1x_5^{-1}x_6^{-1}x_7x_8^{-1}x_9x_{12}x_{13}^{-1}x_{14}^{-1}=1\\
2&x_3x_4^{-1}x_6x_7^{-1}x_{10}x_{11}^{-1}=1\\
3&x_2^{-1}x_4x_5x_{10}^{-1}x_{14}=1\\
4&x_1^{-1}x_2x_3^{-1}x_8x_9^{-1}x_{11}x_{12}^{-1}x_{13}=1.
\end{array}
\end{equation}

For $X'$ the same rule, using the second row of
Table~\ref{tab:endpoints}, gives
\[
\begin{array}{c|l}
\text{initial sheet}&\text{face relation}\\ \hline
1&x_1x_4x_7^{-1}x_9x_{12}^{-1}=1\\
2&x_2^{-1}x_5x_6^{-1}x_{10}x_{11}^{-1}x_{12}x_{14}^{-1}=1\\
3&x_1^{-1}x_2x_3x_4^{-1}x_5^{-1}x_6x_7x_8^{-1}x_{13}=1\\
4&x_3^{-1}x_8x_9^{-1}x_{10}^{-1}x_{11}x_{13}^{-1}x_{14}=1.
\end{array}
\]

\subsection{Computing the monodromy}\label{sec:hurwitz}
We compute the monodromy of the fibre by the standard technique of
lifting braids (cf.~\cite{Auroux}). As the parameter varies
along a loop, the $14$~branch values of the quartic projection
trace a braid in $\CC\times[0,1]$. The idea is to express a loop in $C$ as the lift of a
word in meridians on $\PP^1_u$, apply the Artin action of the braid to this
word~\cite[\S5.2]{Shimada}, and lift the resulting word back to $C$.

Each of the $n$~loops $\delta$ (Appendix~\ref{app:loops} for $X$
and Appendix~\ref{app:g8loops} for $X'$) follows a
segment from $t_0$ to a square $W$ enclosing one point of $\CC\setminus U$,
goes once counterclockwise around $\partial W$ and retraces the segment.

As $t$ runs along $\delta$, we move the branch values of $p_t$ while
keeping $u_*$ fixed. Appendices~\ref{app:roots} and~\ref{app:g8loops}
verify that $u_*$
remains a regular value. Of the $4$~points above $u_*$,
the one starting at $p_1$ must follow the section, since $p_t(s(t))=u_*$
and the lift is unique. Thus~\eqref{eq:variation} applies, independently
of how the other $3$~points move. Indeed, for $X'$ the loop
about $t=-1$ interchanges $p_3$ and $p_4$.

\begingroup
\setlength{\abovedisplayskip}{6pt plus 2pt minus 3pt}
\setlength{\belowdisplayskip}{6pt plus 2pt minus 3pt}
\setlength{\belowdisplayshortskip}{4pt plus 2pt minus 2pt}
Fix one of the parameter loops $\delta$ and let $M$ be
transport along $\delta^{-1}$. We record clockwise crossings as positive,
whereas the Artin generators are counterclockwise half-twists.
Transport along $\delta$ induces $M_*^{-1}$.

Given a word $w(x)$ in the $x_j^{\pm1}$, we compute a word $w'(x)$
representing $M_*(w(x))$ by following the diagram down the left side,
across the bottom and up the right side.
\[
\begin{array}{@{}r@{\enspace}c@{\quad}c@{\quad}c@{\enspace}l@{}}
 & w(x) & \xrightarrow{\makebox[5em]{$\scriptstyle M_*$}} & w'(x) & \\[5pt]
 \text{expand using~\eqref{eq:gen}} & \Big\downarrow
    && \Big\uparrow & \text{collapse }T \\[5pt]
 & E(e) && F(e) & \\[5pt]
 e_j\mapsto c_j & \Big\downarrow
    && \Big\uparrow & \text{lift starting at }p_1 \\[5pt]
 & E(c) & \xrightarrow{\makebox[5em]{$\scriptstyle\text{Artin action}$}} & E'(c) &
\end{array}
\]
The bottom row consists of loops based at $u_*$ in
$\PP^1\setminus\{b_1,\ldots,b_{14}\}$.

First we write $w(x)$ as the lift of a loop in $\PP^1$. Each $x_j$ is the
class of $\alpha_{i_j}e_j\alpha_{k_j}^{-1}$, so $w(x)$ gives a closed walk
$E(e)$ in $\Gamma$. We keep the tree paths in this walk, since the monodromy
need not preserve $T$. Let $c_j$ be the positive meridian around $b_j$ based
at $u_*$, with stem along the $j$-th arc. Near $r_j$ the projection is
$z\mapsto z^2$, so one turn around $b_j$ in either direction lifts to half a
turn around $r_j$, which is homotopic to the edge through $r_j$. Thus
replacing each $e_j^{\pm1}$ by $c_j^{\pm1}$ gives a loop $E(c)$ whose lift
starting at $p_1$ represents $w(x)$.

Now we let the branch values move. As $t$ travels along $\delta$ they do not
collide, so their paths in the $\bar u$-plane form a braid in
$B_{14}$, and for $\delta^{-1}$ we get the inverse braid.
We carry $E(c)$ along, keeping $u_*$ fixed, and write the resulting loop as a
word $E'(c)$ in the original meridians. This is the Artin action of the
inverse braid. On the sphere the meridians
satisfy $c_1\cdots c_{14}=1$. The Artin action preserves this product, so we
can compute in the free group $F_{14}$ on the $c_j$, using the representation
$B_{14}\to\operatorname{Aut}(F_{14})$ in Magma~\cite{Magma}
(Appendix~\ref{app:artin}).

Finally we lift the new loop back to $C$. Both $c_j$ and $c_j^{-1}$ exchange
the sheets $i_j$ and $k_j$ and fix the other two. We read
$E'(c)$ from left to right, starting on sheet~$1$, and write $e_j$ when we
move from $i_j$ to $k_j$, $e_j^{-1}$ when we move from $k_j$ to $i_j$, and
nothing when the sheet does not change. This gives the walk $F(e)$. Since
$x_1=x_2=x_3=1$, we can drop the edges of $T$ and replace every other
$e_j^{\pm1}$ by $x_j^{\pm1}$. After free reduction we get $w'(x)$.

As we move $E(c)$ with the branch values, its lift moves with the
fibre, and the lifted base point follows the section.
So the final loop is the lift of $E'(c)$ starting at $p_1$, which gives
\begin{equation}\label{eq:word}
 M_*(w(x))=\bigl[\operatorname{lift}_{p_1}(E'(c))\bigr]
           =[F(e)]=w'(x)\quad\text{in }\pi_1(C,p_1).
\end{equation}

For example, for $X'$ take the loop about $t=\xi$ (Appendix~\ref{app:g8proj}), where the member passes
through an $A_3$ point, and $w=x_{10}$. Here $E(e)=e_{10}e_1^{-1}$ and
$E(c)=c_{10}c_1^{-1}$. The braid carries this to
$E'(c)=c_{11}^{-1}c_{10}^{-1}c_{11}^{-1}c_{10}c_{11}c_{10}c_{11}c_1^{-1}$,
and its lift is
$F(e)=e_{11}e_{10}^{-1}e_{11}e_{10}^{-1}e_{11}e_{10}^{-1}e_{11}e_1^{-1}$.
So $M_*(x_{10})=(x_{11}x_{10}^{-1})^4x_{10}$.
\par\endgroup

\Needspace{9\baselineskip}
\section{The fake quadrics and their fundamental groups}\label{sec:order}

We now construct $S$ and $S'$ as covers of $X$ and $X'$ and find their fundamental
groups. First we need a lemma about the singular points.
Let $Z$ be a normal surface with two nodes and two $A_3$ points, and let $\widetilde Z\to Z$ be its minimal
resolution. We identify $Z^{\reg}$ with the complement of the
exceptional curves. These are $a_1,a_2$ over the two nodes and chains
$b_1,b_2,b_3$ and $c_1,c_2,c_3$ over the two $A_3$ points. They span
$R_0=2A_1\oplus2A_3$ inside $H_2(\widetilde{Z},\mathbb Z)$.

\begin{lemma}\label{lem:link}
Suppose that $K_{\widetilde Z}^2=1$ and $p_g(\widetilde Z)=q(\widetilde Z)=0$. Then each of the four local fundamental groups injects into $H_1(Z^{\reg},\ZZ)$.
Moreover, there is a short exact sequence
\[
 0\longrightarrow R_0^\vee/K_{\widetilde Z}^\perp\longrightarrow H_1(Z^{\reg},\ZZ)
       \longrightarrow H_1(\widetilde Z,\ZZ)\longrightarrow0
\]
in which $R_0^\vee/K^\perp_{\widetilde Z}$ has order~$8$. Here $K_{\widetilde Z}^\perp$
is taken in $H_2(\widetilde Z,\ZZ)$ modulo torsion.
\end{lemma}

\begin{proof}
Noether's formula gives $e(\widetilde Z)=11$, so $b_2(\widetilde Z)=9$ and
$b^+(\widetilde Z)=2p_g+1=1$. Since $K_{\widetilde Z}$ is characteristic and
$K_{\widetilde Z}^2=1$, the lattice $K_{\widetilde Z}^\perp$ is even, unimodular
and negative definite of rank~$8$, hence it is $E_8$. It contains $R_0$ with
index~$8$, since $\det R_0=64$.

Let $N$ be a regular neighbourhood of the exceptional curves, the disjoint
union of four plumbings $N_i$ with intersection lattices $R_i$, and let
$M=\widetilde Z\setminus\operatorname{int}N\simeq Z^{\reg}$. By excision and
Lefschetz duality, $H_2(\widetilde Z,M)\simeq H^2(N)=R_0^\vee$ and
$H_1(\widetilde Z,M)\simeq H^3(N)=0$. In the exact sequence of the pair
$(\widetilde Z,M)$, the map $H_2(\widetilde Z)\to R_0^\vee$ is intersection
with the exceptional curves. It kills $K_{\widetilde Z}$ and the torsion, so
its image is $E_8$. This gives the exact sequence, with $|R_0^\vee/E_8|=64/8=8$.

Each $\partial N_i$ is the link of a singular point, a lens space. The same
sequence for $(N_i,\partial N_i)$ gives $H_1(\partial N_i)=R_i^\vee/R_i$, and
shows that it maps to $H_1(M)$ through $R_0^\vee/E_8$. The element of order~$2$
of this cyclic group is represented by $\frac12a_j$, $\frac12(b_1+b_3)$ or
$\frac12(c_1+c_3)$. These classes are not in the even lattice $E_8$, since
their squares are $-\frac12$ or $-1$. Hence each link group injects into $H_1(M)$.
\end{proof}

By Sections~\ref{sec:construction} and~\ref{sec:g8surface}, the lemma applies to $X$ and $X'$.
Both covers are then constructed in the same way. Let $W$ be
either $V$ or $X'$, and take a connected unramified Galois
cover of $W^{\reg}$ of degree~$d=4$ or $8$, respectively. By the Riemann existence theorem
\cite[Theorem~3.4]{Milne} it is algebraic, so we can extend it over the
singular points by normalizing $W$ in its function field. At an $A_{m-1}$ point the local model is
$\CC^2/\mu_m$, with weights $(1,-1)$. If the local fundamental
group injects into the deck group, each component over a punctured
neighbourhood is its universal cover, so the extended cover is smooth
there, with $d/m$ points over the singular point.

\subsection{The first fake quadric}\label{sec:firstgroup}

\noindent\emph{The order.}
For each of the $13$~loops of Appendix~\ref{app:loops} we apply the procedure
of Section~\ref{sec:hurwitz} to $x_4,\ldots,x_{14}$. This gives $116$
nonempty words $M_*(x_j)x_j^{-1}$. By Section~\ref{sec:pencil}, together with the $3$~tree relations
and $4$~face relations they give a presentation of
$Q=\pi_1(X^{\reg},q_*)$ with $14$~generators and $123$~relators.

Magma then gives $|Q|=32000$ and $Q^{\rm ab}\simeq\ZZ/2\times\ZZ/8$.

The group $Q$ also has a much shorter presentation (see
the file \file{Section_6_1.txt}). It has two generators, $a=x_{12}^{-1}$ and
$b=x_6x_{12}^{-1}$. With $A=a^{-1}$ and $B=b^{-1}$, the $5$~relators are
\begin{center}\ttfamily
AAAA,\quad BBaBBa,\quad BBBAbbaBaaBABABAbA,\\[4pt]
BBabABBabababABAbA,\quad BBababAAbABABBababAAbABA.
\end{center}

\medskip
\noindent\emph{The cyclic cover of $V$.}
We now use $Q$ to construct $S$. Let
$V^\circ=\varphi^{-1}(X^{\reg})$. By Section~\ref{sec:construction},
$V^\circ$ is obtained from $V^{\reg}$ by removing two smooth
points. This does not change the fundamental group. Thus the
double cover $V^\circ\to X^{\reg}$ identifies
$H=\pi_1(V^{\reg})$ with a subgroup of index~$2$ in $Q$.

Each local fundamental group of $V$ injects into $H^{\rm ab}$.
Indeed, the map to the corresponding local group of $X$ is an
isomorphism at either $A_3$ point and the inclusion
$\ZZ/2\hookrightarrow\ZZ/4$ at the node. By Lemma~\ref{lem:link}
applied to $X$, the composite map from each local group of $V$
to $H^{\rm ab}$ and then to $Q^{\rm ab}$ is injective.

The cover $P\to V$ gives a surjection
$\lambda:H^{\rm ab}\to\ZZ/8$. Since the cover is \'etale over
all of $V$, the three local groups lie in $L=\ker\lambda$.
In particular, $L$ contains a cyclic group of order~$4$, so
$|H^{\rm ab}|\ge32$. In Magma we find that the three subgroups
of index~$2$ in $Q$ have abelianizations
\[
  (\ZZ/2)^2\times\ZZ/4,\qquad \ZZ/2\times\ZZ/8,\qquad
  \ZZ/4\times\ZZ/8.
\]
Only the last has order at least~$32$. Thus
$H^{\rm ab}\simeq\ZZ/4\times\ZZ/8$ and $L\simeq\ZZ/4$.

Choose $t\in H^{\rm ab}$ with $\lambda(t)=1$. Since $H^{\rm ab}$
has exponent~$8$, we have
\[
               H^{\rm ab}=L\oplus\langle t\rangle .
\]
Projection onto $L$ is injective on each local group. Let $S$ be
the normalization of $V$ in the function field of the corresponding
connected $\ZZ/4$-cover of $V^{\reg}$. We obtain two smooth points
over the node and one over each $A_3$ point. Thus $S$ is smooth
and $K_S$ is the pullback of $K_V$. In particular $K_S$ is ample
and $K_S^2=8$.

The minimal resolution of $V$ has Euler number $12-2=10$.
The three exceptional chains have Euler numbers $2,4,4$, so
$e(V^{\reg})=0$. Consequently $e(S)=4$ and
$\chi(\mathcal O_S)=1$.

Over $X^{\reg}$ the map $S\to X$ is a connected unramified
cover of degree~$8$. Removing finitely many points from $S$ does not
change its fundamental group.
Thus $\pi_1(S)$ is a subgroup of index~$8$ in $Q$ and
\[
                  |\pi_1(S)|=32000/8=4000.
\]
In particular $H_1(S,\ZZ)$ is finite, so $2q(S)=b_1(S)=0$.
Since $\chi(\mathcal O_S)=1$, we have $p_g(S)=0$. Thus $S$ is a fake quadric.

\medskip
\noindent\emph{The structure.}
The surface $S$ depends on the choice of $t$, and $K=\pi_1(S)$ is the inverse image of
$\langle t\rangle$ under $H\to H^{\rm ab}$. There are four choices of $t$. They
give distinct cyclic subgroups of order~$8$, since $\lambda$
restricts to an isomorphism on each of them. These are all the
cyclic subgroups of order~$8$ in $H^{\rm ab}$, as there are
$16$ elements of order~$8$ and each subgroup has four generators.
Magma verifies that none of the four inverse images is normal in
$Q$. Thus $S\to X$ is non-Galois. Since $K$ is normal in $H$
and $H$ has index~$2$ in $Q$, we have $N_Q(K)=H$. The four
subgroups therefore form two conjugacy classes in $Q$. Thus the
four covers of $V$ give two isomorphism classes of covers of $X$.
Using \texttt{IsIsomorphic},
we verify that all four groups $K$ are isomorphic to
\[
        \operatorname{Heis}(\mathbb F_5)\rtimes\ZZ/32.
\]
To describe the conjugation action of a generator $c$ of $\ZZ/32,$ we view $\operatorname{Heis}(\mathbb F_5)$
as the group of upper unitriangular matrices in ${\rm GL}(3,\mathbb F_5).$ We get
\[
                   c^{-1}xc=y,\qquad c^{-1}yc=x^2,
\]
where $x$ and $y$ are the matrices
\[
  x=\begin{pmatrix}
       1&1&0\\
       0&1&0\\
       0&0&1
     \end{pmatrix},
  \qquad
  y=\begin{pmatrix}
       1&0&0\\
       0&1&1\\
       0&0&1
     \end{pmatrix}.
\]
The two conjugation relations kill $x$ and $y$ in the abelianization,
so $H_1(S,\ZZ)\simeq\ZZ/32$. The centre of $\pi_1(S)$ is
$\langle c^8\rangle\simeq\ZZ/4$, as verified in Magma.
This proves the assertion of Theorem~\ref{thm:main} for $S$.

\subsection{The second fake quadric}\label{sec:secondgroup}

\noindent\emph{The order.}
We do the same for $X'$. The $18$ finite loops of Appendix~\ref{app:g8loops}
give $132$ nonempty words $M_*(x_j)x_j^{-1}$.
For example, the loop about $t=\xi$ from the end of Section~\ref{sec:hurwitz}
gives only the word $(x_{11}x_{10}^{-1})^4$, once for $x_{10}$ and once for $x_{11}$.
The fourth power comes from going around the
member through an $A_3$ point.

Together with the $7$ relations of Section~\ref{sec:curve}, the $132$ words give
a presentation of $Q'=\pi_1((X')^{\reg})$ on $14$ generators with
$139$ relators. Magma gives
\[
       |Q'|=7000,\qquad (Q')^{\rm ab}\simeq\ZZ/2\times\ZZ/4.
\]
As a check, we also computed the monodromy about infinity.
As expected, it gives no new relations.

To obtain a short presentation of $Q'$, we eliminate all generators
except $x_{11},x_{12},x_{14}$ from the presentation with $139$ relators.
We then change generators by setting
\[
       c=x_{14},\qquad b=x_{12}c^{-1}x_{11}^{-1},\qquad
       a=b^{-1}c^{-1}x_{12}b .
\]
With $A=a^{-1}$, $B=b^{-1}$ and $C=c^{-1}$, the five relators are
\begin{center}\ttfamily
CBacba,\quad CBCbCacA,\quad CABCbbaB,\quad CbAbaBab,\quad CBACbCBACb.
\end{center}
We verify this presentation of $Q'$ in Magma (see the ancillary file \file{Section_6_2.txt}).

\medskip
\noindent\emph{The abelian cover of $X'$.}
Since $H_1((X')^{\reg},\ZZ)=(Q')^{\rm ab}\simeq\ZZ/2\times\ZZ/4$, the
maximal abelian cover of $(X')^{\reg}$ has degree~$8$. Let $S'$ be the
normalization of $X'$ in the function field of this cover.
By Lemma~\ref{lem:link} applied to $X'$, each local group injects
into the deck group. We obtain four smooth points over each node and two over
each $A_3$ point. Thus $S'$ is smooth and $K_{S'}$ is the pullback
of $K_{X'}$. In particular $K_{S'}^2=8$.

Let $\widetilde{X'}$ be the minimal resolution of $X'$. By Section~\ref{sec:g8surface},
$e(\widetilde{X'})=11$, and the four chains have total Euler number
$2\cdot2+2\cdot4=12$. Thus
\[
       e(S')=8(11-12)+2\cdot4+2\cdot2=4,\qquad
       \chi(\mathcal O_{S'})=1 .
\]

The cover of $(X')^{\reg}$ corresponds to the commutator subgroup $[Q',Q']$.
Adding the $12$ points above the singularities leaves the fundamental
group unchanged. Hence
\[
     \pi_1(S')\simeq [Q',Q'],\qquad |\pi_1(S')|=7000/8=875.
\]
Finiteness gives $q(S')=0$, and $\chi(\mathcal O_{S'})=1$. Thus $p_g(S')=0$.

As seen in the proof of Lemma~\ref{lem:link}, the eight exceptional curves
on $\widetilde{X'}$ have linearly independent classes and $b_2(\widetilde{X'})=9$.
Hence $X'$ has Picard number one. Since $K_{X'}$ has degree~$2$ on a general
member of the pencil (Section~\ref{sec:g8surface}), it is ample. So is its
pullback $K_{S'}$.
Thus $S'$ is a fake quadric.

\medskip
\noindent\emph{The structure.}
Let $P_5$ and $P_7$ be Sylow $5$- and $7$-subgroups of $[Q',Q']$.
Magma verifies that both are normal and that $P_5$ is nonabelian of
exponent~$5$. Since $|P_5|=5^3$, it is isomorphic to the Heisenberg
group $\operatorname{Heis}(\mathbb F_5)$. We have
$[P_5,P_7]\subseteq P_5\cap P_7=\{1\}$, so $P_7$ acts trivially on $P_5$ and
\[
        \pi_1(S')\simeq\operatorname{Heis}(\mathbb F_5)\times\ZZ/7.
\]
The centre of the Heisenberg group coincides with its commutator
subgroup and has order~$5$. Hence $H_1(S',\ZZ)\simeq(\ZZ/5)^2\times\ZZ/7$
and the centre of $\pi_1(S')$ is isomorphic to $\ZZ/5\times\ZZ/7\simeq\ZZ/35$.

\medskip
\noindent\emph{The Godeaux surface.}
Lemma~\ref{lem:link} gives $H_1(\widetilde{X'},\ZZ)=0$, since the first
two nonzero groups in the sequence both have order~$8$. The group
$\pi_1(\widetilde{X'})$ is a quotient of $Q'$ and hence solvable, so it is trivial.
In particular $\operatorname{Pic}(\widetilde{X'})$ is torsion-free, by the
exponential sequence and the universal coefficient theorem.
As $q(\widetilde{X'})=0$, numerical equivalence on $\widetilde{X'}$ implies linear equivalence.
Applying this on the resolution of $T$, and descending, gives
$H\equiv3\rho^*K_{X'}$ and $L+\sum_{i=1}^4 E_i\equiv2\rho^*K_{X'}$, since $H-3\rho^*K_{X'}$ is
orthogonal to $\rho^*K_{X'}$ and to the $E_i$ and has square~$0$, so it vanishes
in the negative definite lattice $E_8$.
Riemann--Roch and vanishing give $h^0(X',2K_{X'})=2$, so the
pencil used for $X'$ is indeed the complete bicanonical pencil.
This finishes the proof of Theorem~\ref{thm:main}.\hfill$\square$

\appendix
\begingroup
\small
\setlength{\abovedisplayskip}{7pt plus 2pt minus 4pt}
\setlength{\belowdisplayskip}{7pt plus 2pt minus 4pt}
\setlength{\belowdisplayshortskip}{5pt plus 2pt minus 3pt}
\section{The first pencil and its quartic projection}\label{app:model}

\emph{The bicanonical pencil.}
Let $H(y_0,y_1,y_2,y_3)=0$ be the bicanonical octic of
Section~\ref{sec:findX}, whose normalization $\widehat X$ is the double
cover of the $(\ZZ/2\ZZ)$-Godeaux surface $X$. There is one such octic
for each solution of $r^4+r^3+3r^2+2r+4=0$, with its equation explicitly
given in the ancillary file \file{Appendix_A.txt}.
We pick $r$ to be
\[
 r=\frac{1}{4}\Bigl(-1-\sqrt{5}-\mathrm{i}\sqrt{2(13-\sqrt{5})}\Bigr)
 \simeq -0.809017-1.159953i.
\]
The covering involution of $\pi:\widehat X\to X$ acts on
$H^0(\widehat X,2K_{\widehat X})$ by
\begin{equation}\label{inv_y}
 (y_0,y_1,y_2,y_3)\longmapsto(y_0,-y_1,y_2,-y_3)
\end{equation}
and $X$ is the normalization of the quotient of the octic by this involution.

We restrict the projection from $\PP^3$ to $\PP^1$ with
coordinates $y_0$ and $y_2$ to the octic. This projection descends to
a rational map from $X$ to $\PP^1$ given by the global sections of
the bicanonical line bundle, since the pullbacks of these sections to
$\widehat X$ are spanned by $y_0$ and $y_2$. We denote by $t=y_2/y_0$
the coordinate on the base of this pencil and define $D_t\in|2K_X|$
by $\pi^*D_t=\{y_2-ty_0=0\}$ on $\widehat X$. It is a smooth curve
of genus~$4$ for a generic value of $t$.

The fibre $D_\infty=\{y_0=0\}$ is non-reduced. Specifically, $y_0$
is the square of the global section $x$ of $K_X+\tau$ where $\tau$ is
the line bundle of order~$2$ that gives the cover $\widehat X\to X$;
in what follows, we will write $D_\infty=2C_\tau$ to indicate that.

On the indeterminacy locus $y_0=y_2=0$ of the projection, the octic
equation reduces to $(y_1^2-dy_3^2)^4=0$, with some nonzero complex
number $d$ whose square root does not lie in $\QQ(r)$.
Thus $C_\tau\cap D_0$ is finite with a point over each of
$u=\pm\sqrt d$. This shows that both intersections are transverse at
two smooth points on $X$ since
$C_\tau\cdot D_0=(K_X+\tau)\cdot(2K_X)=2$. These intersection points
do map to non-normal points of the octic.

\emph{Special members of the pencil.}
We want to compute values of $t\in\CC$ for which $D_t$ is singular
on $X$ or contains a singular point of $X$.
We test smoothness on the \'etale cover $\widehat X$, which we embed
into $\PP^7$ with coordinates $(X_0:\ldots:X_7)$ via global sections
of the tricanonical line bundle.
For $t\ne\infty$, the curve $\pi^*D_t$ is smooth at the points with
$X_0=x^3=0$, since these are precisely the points over the base locus,
where $x$ and $y_2$ are local parameters and the curve $D_t$ has equation
$y_2-tx^2=0$. In the tricanonical chart $X_0\ne0$ we have $t=X_2/X_0$
since $X_2=xy_2$.

Set $X_0=1$ and $X_2=t$ in the equations of $\widehat X$. The resulting
curve is singular precisely where the Jacobian in the remaining $6$~variables has rank less than~$5$. As $t$ varies, Magma finds a $0$-dimensional
scheme of degree~$42$, with reduced subscheme of degree~$26$.
Eliminating $X_1,X_3,\ldots,X_7$ from the ideal of the reduced subscheme
gives a square-free polynomial $\Phi(t)\in\nobreak \QQ(r)[t]$ of degree~$13$.
Its roots are precisely the finite values of $t$ for which $D_t$ is singular.
The covering involution of $\pi$ pairs $26$~singular points of the
special fibres, so each such $D_t$ has a single singular point.

For $\Phi(t)\ne0$ the smooth Cartier curve $D_t$ lies in $X^{\reg}$ and
has multiplicity~$1$ at each successive base point. Thus
$f^{-1}(t)\simeq D_t$ and $t\in U$ (Section~\ref{sec:pencil}).

Since $\pi$ is \'etale, each of the $4$~singular points
of $X$ lifts to two singular points of $\widehat X$. All $8$~lie in
the chart $X_0\ne0$. The curve Jacobian has rank~$4$ at each of them,
so all $8$~are among the $26$~points detected above.

\emph{The quartic.}
The quotient of the open subset $y_0y_3\ne0$ of $\PP^3$ by the
involution~\eqref{inv_y} is $\CC^2\times\CC^*$ with coordinates
\[
  t=\frac{y_2}{y_0},\qquad u=\frac{y_1}{y_3},\qquad
  \text{and}\qquad v=\left(\frac{y_3}{y_0}\right)^2.
\]
The corresponding open subset in $X$ is therefore the normalization
of the image of the octic, rewritten as a quartic $F=0$ in the
coordinates $(t,u,v)$. More precisely, we get
\begin{equation}\label{Dt}
\begin{gathered}
 F(t,u,v)=-t^4q(t)^2+\sum_{j=1}^4 c_j(t,u)v^j=0,\\[2pt]
 \text{where}\quad q(t):=t^2+b_9t+b_8,\qquad c_4(t,u)=-(u^2-d)^4.
\end{gathered}
\end{equation}
We use the somewhat strange notation for the constants $b_8,b_9$ to
match the conventions of~\cite{DiasRito}, and $c_i$ are some explicit
polynomials in $(t,u)$.
For $tq(t)\ne0$ the centre $[1:0:t:0]$ of projection to
$[y_1:y_3]$ lies off the octic. Thus the projection is finite
on each plane section and induces a finite map
$p_t\colon D_t\to\PP^1_u$. Its degree is~$4$ on the generic fibre
by~\eqref{Dt}, hence on every smooth fibre with $tq(t)\ne0$.

\emph{Irreducibility of the singular members with $t\ne\infty$.}
For each root $a$ of $\Phi$ we have $a q(a)\ne0$.
To check that $F(a,u,v)$ is absolutely irreducible we reduce
modulo $9161$ with $r\mapsto7643$.
The reduction of $\Phi$ has $13$~distinct roots. For one root of each
irreducible factor, Magma checks over the field generated by that root
that the quartic is irreducible and has a smooth rational point.
It is therefore absolutely irreducible. Indeed, the unique geometric
component through this point is fixed by Frobenius.
The coefficient of $u^8v^4$ is $-1$, so reduction preserves the total
degree and any factorization in characteristic~$0$ would persist.

No component of the plane section of the octic lies in $y_0y_3=0$,
by the base locus calculation and $a q(a)\ne0$. Thus every component
of $D_a$ maps onto the irreducible quartic under the finite
normalization map on this chart. At a general point of the quartic
one of $F_u,F_v$ is nonzero, so the total space $F=0$ is smooth there
and normalization is an isomorphism. Hence $D_a$ is irreducible.

\emph{Branching.}
Let $U'=\{t\in\CC:tq(t)\Phi(t)\ne0\}$.
For fixed $t\in U'$, the equations $F=F_v=0$ detect ramification at
smooth points of the quartic model but also hold at its singular points,
where $F_u=0$. Their preimages under normalization are smooth points of
$D_t$ at which $p_t$ need not ramify. Saturating by $F_u$ removes components
consisting entirely of such singular points. We perform the saturation and
elimination with $t$ treated as a variable. Eliminating $v$ in Magma gives
\[
  \bigl((F,F_v):F_u^\infty\bigr)\cap k[t,u]=(B(t,u)),
  \qquad \operatorname{bideg} B=(12,14).
\]
Since the family $D_t$ is smooth and proper over $U'$, the image of its
relative ramification locus is closed in $U'\times\PP^1_u$. It thus
contains the closure of these branch values, cut out by the degree-$14$
homogenization of $B$ in $u$, including any zero at infinity. By the
Riemann--Hurwitz formula, the ramification divisor of $p_t$ has degree
$2\cdot4-2+2\cdot4=14$. Hence, if the $14$~zeros are distinct, $p_t$
is simply branched precisely there. By the implicit function theorem, the branch locus
is locally the union of the $14$~disjoint graphs of these roots.
Appendices~\ref{app:loops} and~\ref{app:roots} verify these hypotheses
along the $13$~loops of Section~\ref{sec:hurwitz}.

\Needspace{10\baselineskip}
\section{Parameter loops and the Magma computation}\label{app:cert}

For $X$, Section~\ref{sec:hurwitz} uses two kinds of data.
First we fix $t=t_0$ and move $u$ around each branch value of $p_{t_0}$.
The two sheets that exchange places give an entry of
Table~\ref{tab:endpoints}. Next we move $t$ along each of $13$~loops
and follow the $14$~branch values of $p_t$. Their crossings give a
braid for each loop.
In both computations we follow the roots numerically and certify their paths using exact rational inequalities.

\subsection{The 13 parameter loops}\label{app:loops}
We need generators of $\pi_1(U,t_0)$, where $U$ is the complex line
with the $13$~roots of $\Phi$ removed. To use the quartic projection,
we choose the loops in the smaller open set $U'$ of
Appendix~\ref{app:model}, avoiding also any collisions of branch values.
We verify these additional conditions in Appendix~\ref{app:roots}.
Our base point is
\[
 t_0=(-21905508587530092+3602879701896397\,\mathrm{i})/2^{57}
      \simeq-0.152+0.025\mathrm{i}.
\]

For each root $a$ of $\Phi$, we take a square $W$ containing $a$ in
its interior. The loop $\delta$ follows the straight segment from $t_0$
to the upper right corner of $W$, goes once counterclockwise around
$\partial W$ and retraces the segment. We call this segment the
\emph{stem} of $\delta$.

Magma isolates the roots of $\Phi$ in disjoint disks of radius $2^{-50}$
using Rouch\'e's theorem. With exact arithmetic we check that the
squares are disjoint, that each contains only its own root, and that
each stem misses the other squares and all $13$~roots. The stems
leave $t_0$ in different directions. So the
$13$~loops form a free basis of $\pi_1(U,t_0)$.

For every root $a$ of $\Phi$, Magma verifies that $B(a,u)$ has a
multiple root by computing its gcd with $\partial_u B(a,u)$.
Of the $13$~values of~$a$, four correspond to members of the pencil through the
singularities of $X$ and $8$ are roots of the irreducible degree-$8$
factor of $\Phi$ over $k$. At the remaining value of~$a$, the curve $D_a$
has an ordinary node at a smooth point of $X$. Both branches at the node
are simply ramified under the quartic projection, and four roots of $B$
coincide.

The coordinates of the squares are in the
ancillary file \file{Appendix_B1.txt}.

\subsection{Certifying the root paths}\label{app:roots}

\begin{figure}[!ht]
  \centering
  \includegraphics[width=0.74\linewidth]{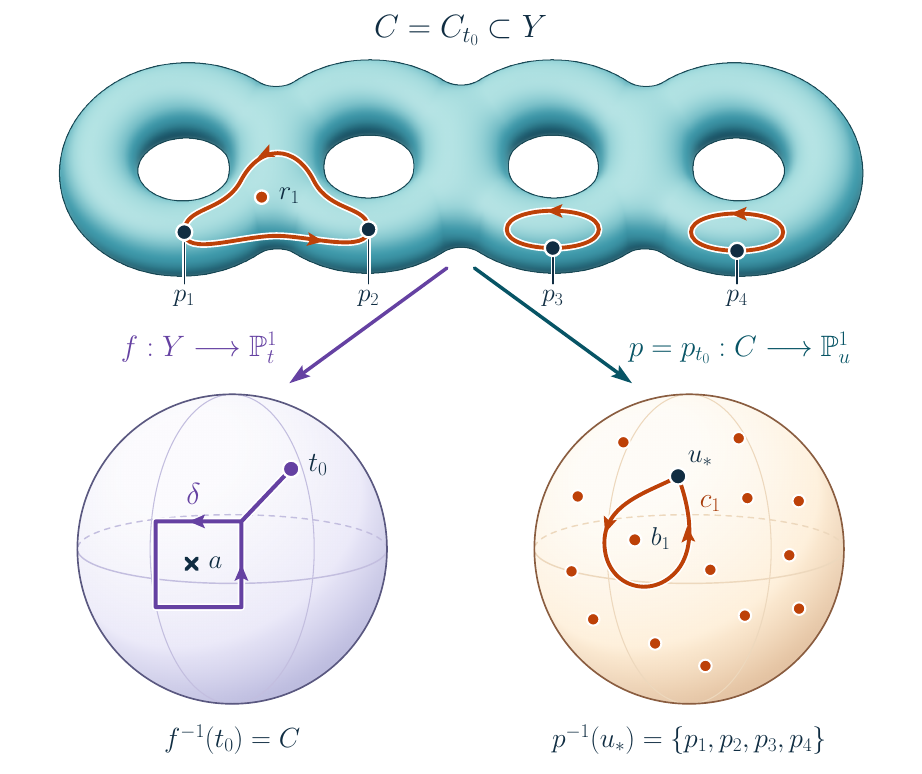}
  \caption{A parameter loop $\delta$ around a root $a$ of $\Phi$ and
    a meridian $c_1$ around the branch value $b_1$ of $p_{t_0}$
    (schematic). The lifts of $c_1$ starting at $p_1$ and $p_4$
    exchange these points. With the stems removed, the two lifts
    together bound a disk around $r_1$. The lifts from $p_2$ and $p_3$
    are closed.}
  \label{fig:fibration}
\end{figure}

\noindent\emph{How we follow a root.}
We use the same test for the $4$~sheets and for the $14$~branch
values in Figure~\ref{fig:fibration}. Suppose that the coefficients
of a polynomial $P$ of degree at most $n$ vary along a path. We know the
labels of its roots at the start of a short step. Magma computes
approximations to the roots at the other end, which we must label.

We first pair each initial approximation with the nearest unused
approximation at the other end. For each proposed pair, let $z$ move
linearly between the two approximations. Choose a radius $R$ smaller
than half the minimum distance from this moving centre to any of the
other moving centres during the step. The disk about $z$ contains a
root whenever
\[
                    n|P(z)|<R|P'(z)|.
\]
Indeed, if all roots $w_i$ were outside the open disk, then
\[
       \left|\frac{P'(z)}{P(z)}\right|
       =\left|\sum_i\frac{1}{z-w_i}\right|\leq\frac{n}{R},
\]
a contradiction. This argument counts roots with multiplicity
(cf.~\cite[Lemma~5.2]{BessisMichel}).

To check the inequality throughout the step, parametrize it by
$-1\leq s\leq1$. After clearing a common denominator, write
\[
       P_s(z(s))=\sum_j a_js^j,\qquad
       P_s'(z(s))=\sum_j d_js^j,
\]
where the prime denotes differentiation in the root variable.
By the triangle inequality it suffices to check
\[
      n\sum_j|a_j|<
        R\left(|d_0|-\sum_{j\geq1}|d_j|\right).
\]
Magma encloses the coefficients using rational bounds on their real
and imaginary parts and uses rational upper and lower bounds for the
absolute values in this test.

If the test fails for any disk, we bisect the step and try again.
Otherwise each of the $n$~disjoint disks contains a root at every
instant. Thus $P$ has degree $n$ and each disk contains exactly one
simple root. By continuity each root stays in its disk throughout the
step, which certifies the proposed matching. At a shared endpoint
we use the same centres for both steps, so the labels agree even
if the radii change.

\smallskip
\noindent\emph{Computing the endpoint labels.}
Fix $t=t_0$. At the base point $q_*$ of the pencil we have $y_0=0$
and $y_3\ne0$. To include this point in the quartic model~\eqref{Dt},
we use
\[
 w=1/v=(y_0/y_3)^2,\qquad G(t,u,w)=w^4F(t,u,1/w).
\]
The constant term of $G$ is $-(u^2-d)^4$. Magma checks that the
coefficient $c_3(t,u_*)$ of $w$ is a nonzero constant. Thus the
section gives the simple root $w=0$ over $u_*$. The leading coefficient
$-t_0^4q(t_0)^2$ is nonzero. We isolate the $4$~roots at $u_*$ in
disjoint disks, label $w=0$ by $1$ and label the others by $2,3,4$
in order of increasing real part.

In the coordinate $\bar u=\lambda/(u-u_*)$ of Section~\ref{sec:curve},
we enclose the $14$~branch values in disjoint vertical strips, ordered
from left to right. Within the $j$-th strip we take a small square
around $b_j$ with top midpoint $q_j$. We descend vertically from
infinity to $q_j$, go once counterclockwise around the square and
retrace the stem. This represents the meridian $c_j$ of
Section~\ref{sec:hurwitz}, since we can deform the stem to the
original ray within the strip. On the stem we use
\[
 \bar u=q_j+\mathrm{i}\frac{1-s}{s},\qquad
 u=u_*+\frac{\lambda s}{\mathrm{i}+(q_j-\mathrm{i})s},
 \qquad 0<s\leq1.
\]
The second expression extends to $s=0$ with value $u_*$.

We apply the disk test with $n=4$ to $G(t_0,u,w)$ along the stem
and around the square. The $4$~roots remain distinct, so the points
we follow are smooth points of this model and lift uniquely to its
normalization. After one circuit of the square exactly two labels
have exchanged places. Retracing the stem gives the same exchange
at $u_*$, hence the pair $(i_j,k_j)$ in Table~\ref{tab:endpoints}.

\smallskip
\noindent\emph{Drawing the braid.}
We now let $t$ move along one of the loops $\delta$ of
Appendix~\ref{app:loops}. Magma isolates the $3$~zeros of $tq(t)$
as above and verifies that all $13$~loops avoid them. Thus the loops
lie in $U'$. To follow the branch values in the $\bar u$-plane we
apply the disk test with $n=14$ to
\[
       \overline B(t,\bar u)=\bar u^{14}B(t,u_*+\lambda/\bar u).
\]
Here $\bar u=0$ represents $u=\infty$. The $14$~disjoint disks
certify $14$~distinct finite roots throughout each loop. In particular
$u_*$, now at infinity, remains a regular value.

Write $t=\delta(s)$, $0\leq s\leq1$. Each moving branch value
$\bar u=x(s)+\mathrm{i}y(s)$ traces a strand
\[
                    s\longmapsto(x(s),s,y(s))
                    \quad\text{in }\mathbb R^3.
\]
A slice at fixed $s$ shows the $14$~branch values. Projecting onto the
$(x,s)$-plane gives the braid diagram. At a crossing we draw the
strand with the larger imaginary part over the other.

We can replace each root path by the chords joining its successive
approximations, since moving each root straight to its disk centre
gives no collisions. At $t_0$ we join the roots to the centres within
the disjoint vertical strips, which gives no crossings.

Magma computes the crossing times of the projected chords exactly.
It checks that no crossing occurs at a subdivision point, that the
times are distinct and that the two imaginary parts at each crossing
are different. Numbering the strands from left to right just before
each crossing, we record $+i$ if strand $i$ passes over strand $i+1$
and $-i$ if it passes under. For each $\delta$ we obtain two lists,
one for the outward stem and one for $\partial W$.

\subsection{From the braid to the monodromy relations}\label{app:artin}
Appendix~\ref{app:roots} gives two lists of crossings for each $\delta$,
one for the outward stem and one for $\partial W$. For the return stem
we take the first list backwards with opposite signs.
Write $(s_1,\ldots,s_m)$ for the full list for $\delta$.

A recorded crossing $+i$ is clockwise, whereas the Artin generator
$\sigma_i$ is a counterclockwise half-twist. Thus the braid of
$\delta$ and its inverse are, respectively,
\[
 \sigma_{|s_1|}^{-\operatorname{sgn}(s_1)}\cdots
 \sigma_{|s_m|}^{-\operatorname{sgn}(s_m)}
 \qquad\text{and}\qquad
 \sigma_{|s_m|}^{\operatorname{sgn}(s_m)}\cdots
 \sigma_{|s_1|}^{\operatorname{sgn}(s_1)}.
\]
So for $\delta^{-1}$ the two changes of sign cancel, and we simply read
the list backwards, with its signs as the exponents.

We apply the letters of this inverse braid from left to right.
The right Artin action~\cite[(4.1)]{Shimada} gives
\[
 \sigma_i\colon (c_i,c_{i+1})\longmapsto(c_ic_{i+1}c_i^{-1},c_i),
 \qquad
 \sigma_i^{-1}\colon (c_i,c_{i+1})\longmapsto(c_{i+1},c_{i+1}^{-1}c_ic_{i+1}).
\]
All other meridians are fixed.

We check that the substitutions preserve $c_1\cdots c_{14}$. We also
verify, for each of the $13$~braids, that every transported meridian
induces the same permutation of the $4$~sheets as the original meridian.

\section{The second pencil and its monodromy}\label{app:g8}
We describe how the equations in Section~\ref{sec:g8model}
give the input to the computation of Section~\ref{sec:secondgroup}.

The following two arrays give the coefficients of the cubic
$\mathcal C_+$ of Section~\ref{sec:g8model}, computed from the $\ell_j$
there. Each pair $(i,j)$ stands for $i+j\omega$.
\[
\renewcommand{\arraystretch}{1.04}
\begin{array}{c|rrrr}
 &1&z&z^2&z^3\\ \hline
 a^3&(206466,-50508)&(-25254,77524)&(50552,-369606)&(-779190,439858)\\
 a^2b&(-665006,67128)&(750748,-344608)&(-2008680,542820)&(1985694,141694)\\
 a^2c&(-294546,-155940)&(534440,21436)&(-85596,-736536)&(-1665486,630502)\\
 a^2d&(-251142,4622)&(584858,122626)&(-542868,21372)&(986154,-229244)\\
 ab^2&(520726,91550)&(-689140,69232)&(1187664,285166)&(8142,-626202)\\
 abc&(157878,326040)&(-124658,266178)&(-867352,6006)&(439514,952078)\\
 abd&(99262,18018)&(-523206,-203770)&(606768,326076)&(-216782,-754358)\\
 ac^2&(40924,112104)&(-968454,509678)&(2105620,-380326)&(-4135606,-62682)\\
 acd&(99722,5710)&(-666994,-179512)&(337840,419346)&(2229788,-681282)\\
 ad^2&(69916,-54480)&(-102952,-6288)&(-284772,51912)&(418946,153876)\\
 b^3&(-22782,-67994)&(41626,16052)&(93830,-164356)&(-399180,77956)\\
 b^2c&(318854,-119040)&(109948,-279026)&(246624,121152)&(108824,-429302)\\
 b^2d&(-86850,50074)&(119680,94886)&(156078,-102920)&(-234296,96308)\\
 bc^2&(341064,70090)&(568608,-306244)&(339808,-221898)&(-431740,-332236)\\
 bcd&(-281028,56412)&(212584,39696)&(-187620,507356)&(947066,-387848)\\
 bd^2&(-113894,7066)&(84880,49564)&(-118776,-109054)&(81476,99506)\\
 c^3&(-38640,89752)&(9524,-198258)&(1014088,275708)&(877442,-1272606)\\
 c^2d&(-122796,72826)&(505730,-170920)&(-1982828,677626)&(2029674,243734)\\
 cd^2&(-139902,-62664)&(100054,100684)&(-100272,-330450)&(-405288,494446)\\
 d^3&(38334,3926)&(-39014,1394)&(156168,-36234)&(-218568,-8326)
\end{array}
\]
\[
\renewcommand{\arraystretch}{1.04}
\begin{array}{c|rrr}
 &z^4&z^5&z^6\\ \hline
 a^3&(550106,70688)&(224990,-289588)&(-120428,82038)\\
 a^2b&(712978,-678228)&(-1288258,160398)&(252574,17042)\\
 a^2c&(2299650,206044)&(-191442,-144308)&(-123592,-25642)\\
 a^2d&(-1532204,270562)&(797876,-127510)&(-155008,9410)\\
 ab^2&(-1053124,201008)&(-240030,157590)&(211874,-14334)\\
 abc&(405042,-834666)&(-1064658,-885722)&(168812,379544)\\
 abd&(-35100,873650)&(714114,-473864)&(-318746,117864)\\
 ac^2&(1088920,931106)&(1129720,-1325140)&(-300602,361292)\\
 acd&(-2532388,-72520)&(1833726,668206)&(-462708,-262012)\\
 ad^2&(-243208,-171018)&(-82256,57070)&(33162,3080)\\
 b^3&(103732,91282)&(69864,10126)&(66170,-3384)\\
 b^2c&(-696834,36024)&(-144948,97454)&(7878,221362)\\
 b^2d&(345978,-57102)&(-186490,-79474)&(-20148,20220)\\
 bc^2&(1376710,-194458)&(502944,-216602)&(-1175260,295834)\\
 bcd&(-1620862,398254)&(1239494,-164852)&(-323406,-97752)\\
 bd^2&(20300,-88270)&(-53952,84806)&(50696,-25472)\\
 c^3&(-681592,996422)&(1669624,7860)&(-943078,-199188)\\
 c^2d&(-1305786,-912998)&(-677790,802970)&(610338,-219042)\\
 cd^2&(842452,-309070)&(-285654,48106)&(-11542,-21960)\\
 d^3&(90902,41746)&(-51342,-24922)&(26742,13284)
\end{array}
\]

\subsection{Coordinates and projection}\label{app:g8proj}
The coordinates in~\eqref{eq:qz} have the advantage of a small field of
definition. For the projection we prefer to put the four sections at
the coordinate vertices. We work over $\QQ(\xi)$, where
\[
 235\xi^6-127\xi^5+1602\xi^4+6189\xi^3+5762\xi^2+1537\xi+235=0 .
\]
Choose the root in the upper half-plane with least real part,
$\xi\simeq-1.122353+0.253441\,\mathrm i$. In this field take $h$ with
\[
 5h^3+(3-8\omega)h^2+(8\omega-18)h+5=0,\qquad
 47\xi=-55-17\omega+(168+28\omega)h+(-20+28\omega)h^2.
\]
We use the change of parameter
\[
 z=\frac{N(t)}{D(t)}
   =\frac{(1+\omega)(ht-1-t)}
     {(\omega h-\omega+2)(1+t)-(2h-\omega)t}.
\]
In particular $z(\xi)=(1+\omega)/3$. We obtain the other three
parameters corresponding to singular points of $X'$ by applying
the inverse change of parameter to~\eqref{eq:g8values}.

Here is a way of reproducing the linear change of coordinates without
printing its entries. The ancillary file \file{Appendix_C1.txt} gives the
quadric $q(t,Y)=\sum_{i<j}q_{ij}(t)Y_iY_j$ in variables
$Y_0,\ldots,Y_3$. The six pairs $(i,j)$ are in lexicographic order.
For each pair we give the eight coefficients of $q_{ij}$ in ascending
powers of $t$. Each row consists of a denominator followed by the
six coefficients of the numerator in the power basis of $\xi$.
The six polynomials $q_{ij}$ are independent. Expand
\[
 D^7\mathcal Q(N/D,v)=\sum_{i<j}q_{ij}(t)F_{ij}(v),
       \qquad v=(a,b,c,d)^{\rm t}.
\]
For each $i$, intersect the radicals of the three $F_{jk}$ with
$j,k\ne i$. This gives a line spanned by $v_i$. Put
$c_{ij}=F_{ij}(v_i+v_j)$ for $i<j$. Scale the columns $v_i$ by
\[
        1,\qquad c_{02}/c_{12},\qquad c_{01}/c_{12},\qquad
        c_{01}c_{02}/(c_{12}c_{03}).
\]
For the resulting invertible matrix $M$ we verify the identity
$D^7\mathcal Q(N/D,MY)=\lambda q(t,Y)$ with $\lambda\ne0$
coefficient by coefficient. Repeating~\eqref{eq:glue} for $q$ gives
rank $47$ and determines the cubic $c(t,Y)$ up to scale. By the restriction sequence
of Section~\ref{sec:g8model} these checks identify the surfaces on
both charts. At each vertex the two fibre gradients have wedge
product with entries of degree at most $1$ in $t$, since on changing
charts the extra multiple of the quadric gradient drops out.
The entries span the binary linear forms. This proves that the four
sections meet only smooth points of the fibres. These exact checks
are in the file \file{Appendix_C1.txt}.

For the projection use coordinates $(x:y:v:l)$ with
$Y=(x,y,l,\beta v)$, $\beta=7/8-11\mathrm i/32$. Project to $(v:l)$
and write $w=v/l$. On $l=1$ the equations have the form
\[
  axy+bx+cy+d=0,\qquad
  A x^2y+B x^2+Gxy^2+Hxy+I x+J y^2+L y+M=0,
\]
where the letters now denote polynomials in $t,w$. The coefficient
$a$ depends only on $t$. When $a\ne0$ the centre line cuts out
precisely the first two vertices on the curve, with multiplicity one.
Put $X_0=ax+c$, $Y_0'=ay+b$ and $W_0=bc-ad$. Then $X_0Y_0'=W_0$.
Multiplying the cubic by $a^3$ and using this last relation gives
\[
       kX_0^2+\ell X_0+p+rY_0'+s(Y_0')^2=0.
\]
Consequently $Y_0'$ satisfies the quartic
\[
  F(t,w,Y_0')=s(Y_0')^4+r(Y_0')^3+p(Y_0')^2+\ell W_0Y_0'+kW_0^2=0 .
\]
We use the polynomial
\[
          B_2(t,w)=\frac{27\,\disc_{Y_0'} F}{a^6 W_0^2}.
\]
It has bidegree $(20,14)$. The exact divisions are verified in
the file \file{Appendix_C1.txt}. At the reference parameter the $14$ roots
are simple and $aW_0ks$ is nonzero at each. Thus they are branch
values, and Riemann--Hurwitz shows that they account for all the
ramification. The same holds on a Zariski open set. By closedness of
the relative branch locus, as in Appendix~\ref{app:model}, the
$14$ zeros give the branch values whenever the fibre is smooth,
$a\ne0$ and these zeros are distinct.

\subsection{Locating the other twelve nodes}\label{app:g8nodes}
For each of the first twelve centres in the ancillary file \file{Appendix_C2.txt} we
solve $B_2=(B_2)_w=0$ by Newton iteration, starting with the root
of $(B_2)_w$ at which the relative residual of $B_2$ is smallest.
Write $P=(B_2,(B_2)_w)$ and let
$J$ be its Jacobian in $(t,w)$. For an approximate solution $p_0$
and a numerical inverse $M$ of $J(p_0)$ we verify $\det M\ne0$ and
\[
 |(MP(p_0))_i|+
 r\sum_{j=1}^2\ \sup_{\|p-p_0\|_\infty\le r}
 |(I-MJ(p))_{ij}|<r,\qquad i=1,2,\qquad r=2^{-380}.
\]
Thus $p\mapsto
p-MP(p)$ is a contraction of the closed polydisk into itself.
The exact rational bounds in the file \file{Appendix_C2.txt} give
\[
        (B_2)_t(B_2)_{ww}\ne0,\qquad aW_0ks\ne0
\]
at the solutions. The parameter disks are separated from one another
and from the seven values in Section~\ref{sec:g8fibres}.

At such a point the quartic has exactly one double root and two
simple roots. Indeed the discriminant has zero differential at
quartics with a triple root or two double roots. Near the double root
one can complete the square in the quadratic factor. Its discriminant
is $B_2$ times a unit. The conditions on $(B_2)_t,(B_2)_{ww}$ show
that the total space is smooth and the fibre has a node. Since
$aW_0ks\ne0$, the substitution giving the quartic is invertible there.
This proves the assertion used in Proposition~\ref{prop:members}.

\subsection{The loops and the braids}\label{app:g8loops}
Our base point is
\[
  t_0=(-6151917090988098+3206562934687793\,\mathrm i)/2^{53}
        \simeq -0.683+0.356\,\mathrm i .
\]
The rows of the table in the ancillary file \file{Appendix_C2.txt} are indexed from
$0$ to $18$. Rows $0$--$11$ are for the twelve values above,
rows $12$--$14$ for $0,-1,\infty$, rows $15,16$ for the nodes
of $X'$ and rows $17,18$ for its $A_3$ points.

For each finite value let $b$ and $k$ be the dyadic centre and
integer in the corresponding row. Set $v=(t_0-b)2^{-k}$.
Follow the segment from $t_0$ to $b+v$, the square with successive
vertices $b+\mathrm i^jv$ for $0\le j\le4$, and the reversed segment.
The true parameters lie within $|v|/2$ of the centres. The squares
are disjoint, the stems have distinct directions and each misses
all other squares. Thus the $18$ finite loops form a free basis of
$\pi_1(U,t_0)$. For the additional check around infinity we use the
same prescription about $1$ in the coordinate $u$ given by
\[
 t=t_0+\left(\frac78-\frac{607985949695017}{2^{51}}\,\mathrm i\right)
           \frac{u}{1-u}.
\]

We use the method of Appendix~\ref{app:roots} both to label the sheets
and to compute the braids. For each branch value $b_j$ at $t_0$ we
choose a small square in its vertical strip, with top midpoint $q_j$.
On the stem
\[
 w=q_j+\mathrm i\,\frac{1-z}{z},\qquad 0<z\le1,
\]
we put $V=zY_0'$ and use the polynomial
$z^5F(t_0,w,V/z)$, which extends to $z=0$. There we label the
four roots by increasing real part. The third vertex $(0:0:1:0)$
in the coordinates $(x:y:v:l)$ gives the limiting value $\mathrm i$
times the coefficient of $w$ in $b(t_0,w)$, which is the first of
these roots. Thus the section corresponds to sheet~$1$. At $z=1$
we have $V=Y_0'$. Following the four roots once counterclockwise
around the square gives the transposition in Table~\ref{tab:endpoints}.

Along all the parameter loops we verify that $a(t)\ne0$ and that
$B_2(t,w)$ has fourteen distinct finite roots. Thus $w=\infty$
remains a regular value of the projection. As in
Appendix~\ref{app:roots}, Magma certifies the root paths by disjoint
moving disks and computes the crossings of the chords joining their
centres using exact rational arithmetic. The calculations in
the ancillary file \file{Appendix_C3.txt} verify the endpoint pairs and the braids
used in the ancillary file \file{Section_5.txt}.

We apply the Artin action to the inverse braid, as in
Appendix~\ref{app:artin}.
For the loop around $-1$ the transported transpositions are
conjugated by $(3\ 4)$, which fixes the starting sheet. All the
other loops preserve the sheet labels. As a check on the whole
calculation, the file \file{Section_5.txt} verifies that the $19$ inverse
transports, composed in reverse angular order of the stems, act
as the identity on the based surface group. This check uses only
the tree and face relations.

\par\endgroup

\begingroup
\small
\setlength{\parskip}{0pt}
\bibliographystyle{amsplain}
\bibliography{FQ_pi1_finite_Borisov_Rito_Szabo}
\endgroup

\vspace{1cm}
\noindent\begin{minipage}{\textwidth}
\noindent Lev Borisov \vspace{0.1cm}
\\Department of Mathematics, Rutgers University
\\Piscataway, NJ 08854
\\ \verb|borisov@math.rutgers.edu|

\vspace{1cm}

\noindent Carlos Rito
\vspace{0.1cm}
\\ Centro de Matem\'atica, Universidade do Minho -- Polo CMAT-UTAD
\vspace{0.1cm}
\\ Universidade de Tr\'as-os-Montes e Alto Douro, UTAD
\\ Quinta de Prados
\\ 5000-801 Vila Real, Portugal
\vspace{0.1cm}
\\ \url{https://www.utad.pt}, \texttt{crito@utad.pt}

\vspace{1cm}

\noindent Zolt\'an Szab\'o
\vspace{0.1cm}
\\ Department of Mathematics, Princeton University
\\ Princeton, NJ 08544
\\ \texttt{szabo@math.princeton.edu}
\end{minipage}

\end{document}